\documentclass[10pt,a4paper]{article}

\usepackage[T1]{fontenc}
\usepackage{lmodern}
\usepackage{amssymb,mathtools,amsthm}
\usepackage[a4paper,textwidth=372pt,textheight=592pt,top=31mm,footskip=28pt]{geometry}
\usepackage{microtype,needspace,etoolbox}
\usepackage{color}
\usepackage[colorlinks=true,linkcolor=blue,citecolor=blue,urlcolor=blue]{hyperref}
\hypersetup{
  pdftitle={Higher regularity of blow-up curves and cubic asymptotics of velocity levels for a damped wave equation},
  pdfauthor={Firas Kaabi},
  pdfkeywords={Blow-up curve, semilinear wave equation, derivative nonlinearity, scale-invariant damping}
}

\mathtoolsset{showonlyrefs}
\numberwithin{equation}{section}

\newtheorem{theorem}{Theorem}[section]
\newtheorem{proposition}[theorem]{Proposition}
\newtheorem{lemma}[theorem]{Lemma}
\newtheorem{corollary}[theorem]{Corollary}
\theoremstyle{definition}
\newtheorem{hypothesis}[theorem]{Hypothesis}
\newtheorem{remark}[theorem]{Remark}

\newcounter{proofpart}
\AtBeginEnvironment{proof}{\setcounter{proofpart}{0}}
\newcommand{\proofstep}[1]{%
  \par\addvspace{.55\baselineskip}%
  \Needspace{3\baselineskip}%
  \stepcounter{proofpart}%
  \noindent\textup{(\roman{proofpart})}\enspace\textbf{#1.}\enspace\ignorespaces}
\newcommand{\R}{\mathbb R}
\newcommand{\N}{\mathcal N}
\newcommand{\norm}[1]{\lVert #1\rVert}
\newcommand{\loc}{\mathrm{loc}}

\begin{document}
\lefthyphenmin=3
\righthyphenmin=3

\vspace*{1.8\baselineskip}
\begin{center}
{\LARGE Higher regularity of blow-up curves\\[3pt]
and cubic asymptotics of velocity levels\\[3pt]
for a damped wave equation\par}

\vspace{17pt}
{\large Firas Kaabi\par}
\vspace{9pt}
{\fontsize{11}{13}\selectfont
Independent Researcher\par}
\vspace{8pt}
\href{mailto:firaskaabi17@gmail.com}{firaskaabi17@gmail.com}\par
\end{center}

\vspace{13pt}
\begin{abstract}
We study the blow-up curve $t=T(x)$ and the levels $2u_t=M$ for the
equation $u_{tt}-u_{xx}+\mu u_t/(1+t)=|u_t|^p$, with $p>1$ and
$\mu\ge0$. We assume that $T$ has Lipschitz constant less than one and
that $u_t$ tends locally uniformly to $+\infty$ at the curve. If the
Riemann variables $u_t\pm u_x$ are of class $C^m$ near the curve, with
$m\ge2$, we prove that the level times converge to $T$ in $C^m$ on
compact intervals and that $T^{(m)}$ is locally H\"older continuous.
For analytic solutions the convergence holds on a common complex
neighbourhood. For $m\ge3$ we expand the time remaining before blow-up
through cubic order in $(2/M)^{p-1}$. For fixed parameters with
$1<p<2$ the graph determines all the coefficients. For $p=2$ a
logarithmic term can occur, and for $p>2$ a fractional power appears
when the limiting displacement has nonzero second derivative. We give
a sufficient condition on the data for every $p>1$ and $\mu\ge0$, and
analytic examples for every damping strength.
\end{abstract}

\vspace{8pt}
\begin{list}{}{\setlength{\leftmargin}{2.5em}\setlength{\rightmargin}{2.5em}}
\item[]\small

\end{list}
\clearpage

\section{Introduction}
Consider the Cauchy problem
\begin{equation}\label{eq:pde-intro}
 \left\{
 \begin{aligned}
  u_{tt}-u_{xx}+\frac{\mu}{1+t}\,u_t&=|u_t|^p,
    &&x\in\R,\quad t>0,\\
  u(x,0)&=u_0(x),&&x\in\R,\\
  u_t(x,0)&=u_1(x),&&x\in\R,
 \end{aligned}
 \right.
\end{equation}
where $p>1$ and $\mu\ge0$. If $u$ denotes the transverse displacement
of a string, then $u_t$ is its velocity. Multiplication by $u_t$
gives the local energy balance
$$
 \partial_t\!\left(\frac{u_t^2+u_x^2}{2}\right)
       -\partial_x(u_tu_x)
 =u_t|u_t|^p-\frac{\mu}{1+t}u_t^2 .
$$
When $u_t>0$, the source supplies energy at a rate proportional
to $u_t^{p+1}$, while the rate of dissipation is quadratic in $u_t$.

Suppose that $u_t$ tends locally uniformly to $+\infty$ as
$t\uparrow T(x)$ and that $T$ has Lipschitz constant less than one.
For large $M$, let $t=E_M(x)$ denote the branch of the level curve
$$
 2u_t(x,E_M(x))=M
$$
near the graph of $T$. The difference $T(x)-E_M(x)$ is the time
remaining before blow-up when the velocity at $x$ reaches $M/2$.

For this equation, Bchatnia, Hamouda, Kaabi, Sasaki and
Zaag~\cite[Theorem~3.2]{BHKSZ} proved $C^1$ regularity of the
blow-up curve for a class of large smooth initial data.
How many derivatives of $E_M$ converge to the corresponding
derivatives of $T$ as $M\to\infty$? How much of the gap $T-E_M$
is determined by the geometry of the curve?

Suppose that the Riemann variables
$$
 \phi=u_t+u_x,\qquad \psi=u_t-u_x
$$
have $m\ge2$ continuous derivatives in the interior near the graph.
Theorem~\ref{thm:main} gives convergence of $E_M$ to $T$ in $C^m$
on compact intervals. At the highest order the transport equations
need only hold in the sense of distributions. An oscillation
estimate on backward cones gives both convergence and local
H\"older continuity of $T^{(m)}$.

The role of curvature is particularly clear when $p=2$. Take
$m\ge3$ and set $r=2/M$. At a point $x_0$ with $T'(x_0)=0$,
Theorem~\ref{thm:spacing} gives
$$
 \begin{aligned}
 T-E_M
   &=r+\frac12\left(\frac{\mu}{1+T}+T''\right)r^2\\
   &\quad+\frac23(T'')^2r^3\log(1/r)+O(r^3),
 \end{aligned}
$$
where all coefficients are evaluated at $x_0$. Thus nonzero
curvature at a horizontal tangent forces a logarithmic term even
for analytic data. For a constant blow-up time this term vanishes,
although the displacement itself grows logarithmically.

At $p=2$ the coefficient of $r^3$ without the logarithm depends on
the displacement. For $p>2$, the displacement enters at the earlier
order $r^{2+1/(p-1)}$, where $r=(2/M)^{p-1}$. For each $p\ge2$ and
$\mu\ge0$, Section~\ref{sec:examples} gives two solutions with the
same blow-up curve and different level spacings.

\subsection{Related work}
For the undamped equation with source $|u_t|^p$, Sasaki
\cite{Sasaki2018} proved $C^1$ regularity of the blow-up curve for
a class of large smooth data and later studied its limit as the
propagation speed tends to zero \cite{SasakiConvergence2021}.
For the undamped quadratic equation, the stability of generalised
self-similar solutions was studied by Gough \cite{Gough} and by
Liu and Raees \cite{LiuRaees}.

The occurrence of blow-up for small data depends on the damping
strength and the exponent. Palmieri and Tu \cite{PalmieriTu2021}
proved blow-up results for an equation that also allows a mass term.
For \eqref{eq:pde-intro} in one space dimension, Fino and Hamza
\cite{FinoHamza2026} proved global existence for small data when
$0<\mu\le2$ and $p>1+2/\mu$.

For large data, assumptions (A2) and (A4) of \cite{BHKSZ} require
positive lower bounds on both initial Riemann variables and a
bound on their derivatives. The parameter range in
\cite[(1.2)]{BHKSZ} is $\mu>0$ and $1<p<1+2/\mu$.
Theorem~\ref{thm:application} applies for every $p>1$ and $\mu\ge0$.
Its hypotheses involve the sum of the two minima and a pointwise
bound on the individual derivatives. Either initial Riemann
variable may take negative values.

For a source depending on the displacement, Caffarelli and Friedman
\cite{Caffarelli1985,Caffarelli1986} related the differentiability of
the blow-up boundary to the behaviour of rescaled solutions. For
the one-dimensional focusing power equation, Merle and Zaag
\cite{MZjfa07,MZcmp08} determined the blow-up profile and proved
$C^1$ regularity at non-characteristic points. Nouaili
\cite{Nouaili} improved the regularity to $C^{1,\alpha}$.
Azaiez \cite{Azaiez2019} proved the corresponding result for the
vector-valued equation with two real components and established
H\"older continuity of the phase in the complex representation.

For the one-dimensional Liouville equation $u_{tt}-u_{xx}=e^u$,
Godin \cite{Godin2002} studied $C^\infty$ and analytic regularity
of the blow-up curve for the Cauchy problem and for mixed problems.
In the latter case the boundary condition affects regularity at
the endpoint. For a focusing power nonlinearity, Killip and
Vi\c{s}an \cite{KillipVisan} constructed smooth solutions with
a prescribed smooth, uniformly spacelike blow-up curve.

Kadar and Li \cite[Corollary~1.9]{KadarLi} proved smoothness of the
non-characteristic boundary for smooth finite-energy solutions of
the one-dimensional focusing power equation. They use an inverse
power of the solution as a time coordinate. For
\eqref{eq:pde-intro} the corresponding change of variables uses
the velocity,
$$
 r=u_t^{1-p}.
$$
The velocity levels become lines of constant $r$, and the graph
corresponds to $r=0$. The characteristics in these coordinates
are the images of the original light rays.

\subsection{Local assumptions}
Set
$$
 q=\frac{1}{p-1},\qquad \nu(t)=\frac{\mu}{1+t},\qquad
 S=\phi+\psi=2u_t.
$$
Let $D_\pm=\partial_t\pm\partial_x$. Wherever $S>0$,
equation~\eqref{eq:pde-intro} gives the first-order system
\begin{equation}\label{eq:first-system}
 D_-\phi=D_+\psi=\N(t,S),\qquad
 \N(t,S)=2^{-p}S^p-\frac{\nu(t)}2 S .
\end{equation}

\begin{hypothesis}\label{hyp:first-order}
Let $B$ be an open interval and let $T:B\to(0,\infty)$ satisfy
$$
 |T(x)-T(y)|\le a_0|x-y|,\qquad x,y\in B,\qquad 0\le a_0<1.
$$
Let $\Omega$ be an open subset of
$\{(x,t):x\in B,\ 0<t<T(x)\}$. Assume that $(\phi,\psi)$ is a $C^2$
solution of \eqref{eq:first-system} in $\Omega$ and that $S>0$ there.

For every compact interval $K\Subset B$, there exists $d_0>0$ such
that
$$
 \{(x,t):x\in K,\ 0<T(x)-t\le d_0\}\subset\Omega.
$$
Moreover,
\begin{equation}\label{eq:divergence}
 \inf_{x\in K} S(x,T(x)-d)\longrightarrow+\infty
 \qquad\text{as }d\downarrow0.
\end{equation}
\end{hypothesis}

All estimates are local in $x$. The notation $O_K$ denotes a bound
uniform on a compact interval $K\Subset B$, and $f\asymp_K g$
means that $f/g$ lies between two positive constants. These
constants may depend on the solution, the parameters and the
order of differentiation.

Write $d=T(x)-t$. Proposition~\ref{prop:rates} gives
$$
 S\asymp_K d^{-q},\qquad \phi_t,\psi_t\asymp_K d^{-q-1}.
$$
Since $S_t>0$ near the graph, \eqref{eq:divergence} gives a unique
branch $E_M$ there for all large $M$. On this branch,
$$
 r=r_M=(2/M)^{p-1},\qquad T-E_M\asymp_K r_M .
$$
It is convenient to parametrise the levels by $r$. Set
$$
 E(x,r)=E_{2r^{-q}}(x)\quad(r>0\text{ small}),\qquad E(x,0)=T(x).
$$

\subsection{Main results}
\begin{theorem}[Regularity of the graph and its levels]\label{thm:main}
Assume Hypothesis~\ref{hyp:first-order} and let
$\phi,\psi\in C^m(\Omega)$ for an integer $m\ge2$. For each compact
interval $K\Subset B$ there is a $\gamma\in(0,1)$ such that
$T\in C^{m,\gamma}(K)$. With $b=q(1-(T')^2)$, for all sufficiently
large $M$,
\begin{equation}\label{eq:higher-levels}
 \norm{E_M-T}_{C^m(K)}
 +\left\|\frac{T-E_M}{r_M}-b\right\|_{C^{m-1}(K)}
 \le C_K r_M^\gamma .
\end{equation}
If $\phi,\psi$ are smooth, then $T$ is smooth. If they are real
analytic, then $T$ and all sufficiently high levels $E_M$ extend
holomorphically to a common complex neighbourhood of $K$. On that
neighbourhood $E_M\to T$ and $(T-E_M)/r_M\to b$ uniformly.
\end{theorem}

Since $b\ge q(1-a_0^2)>0$, \eqref{eq:higher-levels} gives the
sharp order
$$
 \norm{T-E_M}_{C^{m-1}(K)}\asymp_K M^{1-p}.
$$
The leading coefficient $b$ depends only on the slope of the curve.
The next coefficient involves both the damping and the second derivative
of $T$. Set
$$
 g_T=\nu(T)+T'',\qquad c=\frac12 b g_T+qT'b'.
$$

The behaviour of $S$ near the graph also determines $T''$.
For $|\alpha|<1$, set
$$
 L_\alpha=\partial_x+\alpha\partial_t,\qquad
 A(\alpha)=2[q(1-\alpha^2)]^q .
$$
The direction $\alpha$ stays fixed when $L_\alpha$ is applied
twice. In the next two theorems the exponent $\gamma$ may be
decreased.

\begin{theorem}[Quadratic term and curvature]\label{thm:finite-main}
Under the assumptions of Theorem~\ref{thm:main}, with $r=r_M$,
\begin{equation}\label{eq:second}
 T-E_M=br+cr^2+O_K(r^{2+\gamma})\qquad\text{in }C^{m-2}(K).
\end{equation}
Fix $x_0\in K$, $T_0=T(x_0)$ and $\alpha=T'(x_0)$. For $z\in\R$
and $\rho>0$, set
$$
 (x,t)=(x_0+\rho z,T_0+\rho(\alpha z-1)).
$$
Then, as $\rho\downarrow0$,
\begin{equation}\label{eq:recovery}
 \rho^{q+1}L_\alpha^2 S(x,t)
 =-qA(\alpha)T''(x_0)+O_K(\rho^\sigma).
\end{equation}
Here $\sigma=\gamma$ if $m=2$ and $\sigma=1$ if $m\ge3$.
The estimate is uniform for $x_0\in K$ and for $z$ in any fixed
bounded interval.
\end{theorem}

Taking $z=0$ in \eqref{eq:recovery} recovers $T''(x_0)$ from the
values of $L_\alpha^2 S$ on the vertical line through $x_0$. The
signed curvature, with the graph oriented by increasing $x$, is
$T''(x_0)/(1+\alpha^2)^{3/2}$.

Beyond the quadratic term, the displacement along a level can affect
the spacing.
The identity $\partial_t(\phi-\psi)=\partial_x S$ gives a potential
$u$ on each simply connected strip below the graph, with
$$
 u_t=\frac{S}{2},\qquad u_x=\frac{\phi-\psi}{2}.
$$
If only $\phi$ and $\psi$ are given, $u$ is determined up to an
additive constant. The coefficients below involve only second
derivatives of the displacement traces and hence are independent
of this constant.

Let $\widehat u(x,r)=u(x,E(x,r))$ and denote the remainder after
the quadratic term by
$$
 \mathcal R(x,r)=T(x)-E(x,r)-b(x)r-c(x)r^2.
$$
For $m\ge3$ also set
$$
 \mathcal P=2c g_T-b^2\nu'(T)+2qT'c'-q(b')^2 .
$$

\Needspace{8\baselineskip}
\begin{theorem}[Spacing through cubic order]\label{thm:spacing}
Assume the hypotheses of Theorem~\ref{thm:main} with $m\ge3$.
As $r\downarrow0$ the following expansions hold in $C^{m-3}(K)$.
\begin{enumerate}
\setlength{\itemsep}{4pt}
\setlength{\parsep}{1pt}
\item If $1<p<2$, then
$$
 \mathcal R=k r^3+O_K(r^{3+\gamma}).
$$
\item If $p=2$, the limit
$$
 h=\lim_{r\downarrow0}\bigl(\widehat u(\cdot,r)-b\log(1/r)\bigr)
$$
exists in $C^{m-1}(K)$, and
$$
 \mathcal R=-\tfrac13bb''r^3\log(1/r)+k r^3+O_K(r^{3+\gamma}).
$$
\item If $p>2$, the limit
$$
 u_T=\lim_{r\downarrow0}\widehat u(\cdot,r)
$$
exists in $C^{m-1}(K)$, and
$$
 \mathcal R=-\frac{b u_T''}{q+2}\,r^{q+2}+k r^3+O_K(r^{3+\gamma}).
$$
\end{enumerate}
The cubic coefficient is given by
\begin{equation}\label{eq:cubic}
 3k=\begin{cases}
 \mathcal P-\dfrac{q}{q-1}bb'', & p\ne2,\\[5pt]
 \mathcal P-bh''-\dfrac43bb'', & p=2.
 \end{cases}
\end{equation}
\end{theorem}

For fixed $p$ and $\mu$ with $1<p<2$, the graph determines every
coefficient through cubic order.

For $p=2$, once the graph is known, the coefficient $k$ determines
$h''$. For $p>2$ the coefficient of $r^{q+2}$ determines $u_T''$.
In either case the spacing recovers the corresponding trace up to an
affine function.

\subsection{Outline of the proof}
In Section~\ref{sec:profile} the divergence of $S$ first yields
the growth rates of $\phi_t$ and $\psi_t$. The slopes of the levels of $\phi$ and $\psi$ satisfy
two coupled transport equations. An oscillation estimate on
backward cones gives a common H\"older continuous limit, which
equals $T'$.

Section~\ref{sec:hodograph} introduces the coordinates $(x,r)$.
In these coordinates the ratio $\omega=u_x/u_t$ gives a first-order
system for $E_x$ and $r\omega_x$. In Section~\ref{sec:trace} we
differentiate this system in $x$ and apply the projection of
Section~\ref{sec:projections}. The coupling persists at every order.
Comparison gives uniform bounds, and the cone estimate yields
convergence through order $m-1$ for $E_x$, hence through order $m$
for $E$.

Section~\ref{sec:expansion} derives the expansion of $T-E_M$ and
the estimates for the rescaled blow-up profile.
Section~\ref{sec:analytic} proves analyticity by bounding the Taylor
coefficients uniformly in $r$. Section~\ref{sec:cauchy} constructs
solutions from large data. We conclude with two analytic examples.

\section{Blow-up rates and the tangent to the graph}\label{sec:profile}

Hypothesis~\ref{hyp:first-order} is in force throughout
Sections~\ref{sec:profile}--\ref{sec:analytic}. It requires only
the sum $S=\phi+\psi$ to diverge. The estimates below give the
blow-up rate of each Riemann variable and show that the slopes of
their level curves have a common limit at the graph of $T$.

To treat both characteristic families together, write
$$
 X_1=\phi,\qquad X_2=\psi,\qquad
 \epsilon_1=-1,\qquad \epsilon_2=1
$$
and set
$$
 P_i=\partial_t+\epsilon_i\partial_x,\qquad H_i=\partial_t X_i.
$$
Thus $P_iX_i=\N(t,S)$. For $i=1,2$, the other index is $j=3-i$.

\subsection{Blow-up rates of the Riemann variables}

\begin{proposition}\label{prop:rates}
For every compact interval $K\Subset B$, the estimates
\begin{equation}\label{eq:rates}
 X_1,X_2\asymp_K d^{-q},\qquad H_1,H_2\asymp_K d^{-q-1}
\end{equation}
hold uniformly for $x\in K$ and sufficiently small $d=T(x)-t>0$.
In particular, both Riemann variables are positive and strictly
increasing in time near the graph.
\end{proposition}

\begin{proof}
Along each forward characteristic the depth $d$ is absolutely
continuous. The Lipschitz bound on $T$ gives
\begin{equation}\label{eq:depth}
 1-a_0\le -P_i d\le 1+a_0\quad\text{almost everywhere}.
\end{equation}
A backward characteristic starting at depth $d<d_0$ therefore
reaches the curve $d=d_0$ in time at most $d_0/(1-a_0)$.

Choose a compact interval containing $K$ in its interior. To apply
an estimate for one family along a characteristic of the other,
decrease $d_0$ and restrict the estimate to a slightly smaller
interval. By \eqref{eq:depth}, the intervals can be chosen in
advance so that after finitely many such restrictions the last one
still contains~$K$.

\proofstep{An estimate along each characteristic}
By \eqref{eq:divergence}, choose $d_0$ so small that
$S\ge2$ and
$$
 \N\asymp S^p,\qquad \N_S\asymp S^{p-1},\qquad
 \N_t=\frac{\mu S}{2(1+t)^2}\ge0.
$$
Here $\N_t$ is the partial derivative with $S$ fixed.
Since $P_iX_i=\N>0$, the values of $X_i$ on $d=d_0$ give a lower
bound $X_i\ge-C_0$ for $i=1,2$.

Fix an $i$-characteristic in a smaller strip where both lower
bounds hold. Let $t_b$ be the time at which it meets the curve of
fixed depth forming the lower boundary of this strip. Set
$$
 G_i(t)=\int_{t_b}^t\N_S(\tau,S(\tau))\,d\tau,
$$
where all functions are evaluated along the characteristic. Then
\begin{equation}\label{eq:factor}
 G_i(t)\le C+p\log S(t),\qquad e^{G_i(t)}\le C\N(t,S(t)).
\end{equation}

Indeed, the formula for $\N$ gives
$$
 \N_S=p\frac{\N}{S}+\frac{(p-1)\mu}{2(1+t)}.
$$
The second term has a bounded integral. For the first term,
$dX_i/dt=\N$ reduces the problem to estimating the integral of
$dX_i/S$. The contribution from $X_i\le C_0+1$ is bounded since
$X_i$ increases and $S\ge2$. If $X_i(t)>C_0+1$, then on the
remaining segment, where $X_i>C_0+1$, the lower bound for the
other variable gives $S=X_i+X_j\ge X_i-C_0$. The contribution
from this segment is at most
$$
 \int_{C_0+1}^{X_i(t)}\frac{d\xi}{\xi-C_0}
 =\log(X_i(t)-C_0)\le\log S(t).
$$
This proves the first inequality in \eqref{eq:factor}. The second
follows from $\N\asymp S^p$.

\proofstep{A lower bound for the time derivatives}
Consider the difference
$$
 J_i=2H_i-\N.
$$
The opposite signs of the characteristic speeds give
$P_iX_j=2H_j-\N$ and hence $P_iS=2H_j$. Differentiating
$P_iX_i=\N$ in time gives
$$
 P_iH_i=\N_S(H_1+H_2)+\N_t.
$$
Combining these identities yields
\begin{equation}\label{eq:jump}
 P_iJ_i=\N_S J_i+\N_S\N+\N_t.
\end{equation}

Along the characteristic, \eqref{eq:factor} gives
$e^{-G_i}\N\ge c>0$. It follows that
$$
 \frac{d}{dt}\bigl(e^{-G_i}J_i\bigr)
 =e^{-G_i}(\N_S\N+\N_t)\ge c\N_S.
$$
The initial values $J_i(t_b)$ are uniformly bounded by compactness
of the initial depth curve. Integration from $t_b$ to $t$ yields
$$
 J_i(t)\ge e^{G_i(t)}\bigl(-C+cG_i(t)\bigr)\ge-C'.
$$
The last inequality holds because $y\mapsto e^y(-C+cy)$ is bounded
below for $y\ge0$. Since $\N$ tends uniformly to infinity, it follows
that $H_i\ge\N/3$ near the graph.

\proofstep{Positivity of the differences $J_i$}
Comparing the growth of $J_i$ with that of $S$ requires an upper
bound on $H_i$. Set $\zeta_i=J_i/\N$. Equation~\eqref{eq:jump}
and the identity $P_iS=2H_j$ give
$$
 P_i\zeta_i=\N_S(1-\zeta_i\zeta_j)
             +\frac{\N_t}{\N}(1-\zeta_i).
$$
Since $\zeta_j\ge-C'/\N$ and both $\N_S/\N$ and $\N_t/\N$ are
bounded, the positive part of $\zeta_i$ satisfies
$$
 P_i(\zeta_i)_+\le\N_S+C+C(\zeta_i)_+
$$
at almost every point of the characteristic. Gronwall's inequality
and \eqref{eq:factor} give $(\zeta_i)_+\le C(1+\log S)$.
Together with the lower bound from step~(ii), the identity
$2H_i=\N(1+\zeta_i)$ now gives
$$
  c S^p\le H_i\le C S^p(1+\log S).
$$
After a further reduction of the strip, both estimates hold along
all the characteristic segments used below.

Along an $i$-characteristic, $P_iS=2H_j>0$, so $S$ itself serves
as a parameter. Equation~\eqref{eq:jump} then gives
\begin{equation}\label{eq:increase}
 \frac{dJ_i}{dS}
   =\frac{2\N_S H_i+\N_t}{2H_j}
   \ge c\,\frac{S^{p-1}}{1+\log S}.
\end{equation}
The integral of the lower bound diverges at infinity. The values
of $S$ on the fixed initial depth curve are bounded, and $J_i$
is bounded below there. Thus $J_i\ge1$ whenever $S$ is sufficiently
large. By \eqref{eq:divergence}, this holds throughout a smaller
strip for both $i=1,2$.

\proofstep{Comparison on backward cones}
The inequality $2H_i>\N>0$ gives
$$
 |\partial_x X_i|=|\N-H_i|<H_i.
$$
On a compact portion of a fixed depth curve in this strip,
the strict inequality allows a single choice of $\Lambda>1$ such that
$$
 \mathcal Z_i^\pm=H_i\pm\Lambda\partial_x X_i\ge0
 \qquad(i=1,2).
$$
For each choice of sign the two functions satisfy
\begin{equation}\label{eq:cooperative}
 P_i \mathcal Z_i^\pm=\N_S(\mathcal Z_1^\pm+\mathcal Z_2^\pm)+\N_t.
\end{equation}

Cut the backward cone of a point in the strip at the chosen depth
curve. The truncated cone is a compact subset of $\Omega$, and every
backward characteristic reaches the curve. Since $\N_S,\N_t\ge0$,
integration of \eqref{eq:cooperative} bounds the maximum of the
negative parts on each time slice by a constant times its integral
over earlier slices. Gronwall's inequality gives $\mathcal Z_i^\pm\ge0$
throughout the cone.

Thus $|\partial_x X_i|\le H_i/\Lambda$. Inserting this bound
in $\N=H_i+\epsilon_i\partial_x X_i$ yields
$$
 \frac{\N}{1+\Lambda^{-1}}\le H_i\le
 \frac{\N}{1-\Lambda^{-1}}.
$$
Adding the bounds for $H_1$ and $H_2$ gives $S_t\asymp S^p$.
Since $S$ tends to infinity at the graph, integration of
$-\partial_t(S^{1-p})\asymp1$ at fixed $x$ yields
$$
 S\asymp d^{-q},\qquad H_i\asymp S^p\asymp d^{-q-1}.
$$
Finally, integrating $H_i$ from a fixed depth yields the estimates
for $X_i$ in \eqref{eq:rates}.
\end{proof}

\subsection{An oscillation estimate on backward cones}

The next lemma gives a common limit at the graph for the two
characteristic families. It requires only continuity of the
unknowns, so it applies even at the highest order of differentiation.

If $V$ and $f$ are continuous and $P_iV=f$ in distributions,
the integral identity holds along every characteristic.
Indeed, in the coordinates $(x-\epsilon_i t,t)$ the operator $P_i$
is the time derivative. Subtracting the time integral of $f$ from
$V$ leaves a function constant in time on almost every such line.
Continuity extends the identity to every line.

\begin{lemma}[Common trace]\label{lem:cone}
Let $V_1,V_2$ be continuous in a strip below $T$ and locally uniformly
bounded up to the graph. Suppose that
$$
 P_iV_i=c_i(V_j-V_i)+f_i,\qquad j=3-i,
$$
in distributions. Assume that $c_i$ and $f_i$ are continuous and that,
on each compact subinterval of $B$, the bounds
$$
 0<c\le d\,c_i\le C,\qquad |f_i|\le C
$$
hold for all sufficiently small depths. Then $V_1$ and $V_2$ have a
common trace $V_T$ on $B$. For every $K\Subset B$ there is a
$\beta\in(0,1)$ such that $V_T\in C^{0,\beta}(K)$ and
$$
 |V_i(x,T(x)-d)-V_T(x)|\le C_K d^\beta
 \qquad(x\in K,\ i=1,2).
$$
\end{lemma}

\begin{proof}
Fix $x_0\in K$ and put $T_0=T(x_0)$. In the backward cone
$$
 |x-x_0|\le T_0-t\le \ell,\qquad t<T_0,
$$
the Lipschitz bound on $T$ gives
$$
 (1-a_0)(T_0-t)\le d(x,t)\le(1+a_0)(T_0-t).
$$
Take $\ell$ small enough that the cone lies in the strip over a
slightly larger compact interval.

Denote by $\operatorname{osc}(\ell)$ the difference between the
largest and smallest values taken by the two functions on the base
$t=T_0-\ell$. The main estimate is
\begin{equation}\label{eq:osc}
 \operatorname{osc}(\ell/4)\le\theta\operatorname{osc}(\ell)+C_K \ell
\end{equation}
for some $\theta\in(0,1)$ independent of $x_0$ and $\ell$.

\proofstep{Reduction to a fixed cone}
Set
$$
 y=\frac{x-x_0}{\ell},\qquad
 s=\frac{t-T_0+\ell}{\ell},\qquad s_c=\frac34.
$$
Consider the part of the cone where $0\le s\le s_c$ and
$|y|\le1-s$. There the new coefficients $a_i=\ell c_i$ lie in a fixed
interval $[k_0,k_1]\subset(0,\infty)$. The forcing terms are bounded
by $C_K \ell$.

Keep the coefficients fixed and set the forcing equal to zero.
Write $U=(U_1,U_2)$ for the solution with initial values
$g=(g_1,g_2)$ at $s=0$. Put
$$
 \widetilde P_i=\partial_s+\epsilon_i\partial_y,\qquad
 \widetilde P_i U_i=a_i(U_j-U_i).
$$
The characteristic integral equations have a unique continuous
solution. Indeed, successive differences are bounded by a constant
times $(2k_1s)^n/n!$ at iteration $n$. Comparison follows by
integrating with the diagonal term on the left and applying
Gronwall's inequality to the negative parts. In particular, the
map $\mathcal U g=U(\cdot,s_c)$ is linear, preserves positivity
and fixes every constant pair $(c,c)$.

Adding and subtracting $C_K\ell s$ in both components gives upper
and lower solutions for the forced system with the same initial
values. It therefore suffices to estimate the oscillation of
$\mathcal U g$.

\proofstep{A common lower bound}
Let $I_c=[-1/4,1/4]$. For $g_1,g_2\ge0$, both components satisfy
\begin{equation}\label{eq:mass}
 (\mathcal U g)_i(y)\ge\delta_c\int_{I_c}g_1(z)\,dz
 \qquad(y\in I_c,\ i=1,2),
\end{equation}
where $\delta_c>0$ is independent of $g$. The same portion of the
initial data thus contributes to both components.

To construct a lower solution, set
$$
 \begin{aligned}
 B_2(y,s)&=\frac{k_0}{2}\int_{y-s}^{y+s}g_1(z)\,dz,\\
 B_1(y,s)&=g_1(y+s)
       +\frac{k_0^2}{4}\int_{y-s}^{y+s}(s+z-y)g_1(z)\,dz .
 \end{aligned}
$$
Both functions are nonnegative. Along the first family $y+s$ is
constant, and the weight in the second integral vanishes at the
lower endpoint. Along the second family $y-s$ is constant.
Differentiation along the respective rays therefore gives
$$
 \widetilde P_1 B_1=k_0 B_2,\qquad
 \widetilde P_2 B_2=k_0 g_1(y+s)\le k_0 B_1 .
$$
These identities require only continuity of $g_1$. Since
$k_0\le a_i\le k_1$, the pair $\underline U_i=e^{-k_1s}B_i$
satisfies
$$
 \widetilde P_i\underline U_i
 \le -k_1\underline U_i+k_0\underline U_j
 \le a_i(\underline U_j-\underline U_i).
$$
Its initial values are $(g_1,0)$, so comparison gives
$U_i\ge\underline U_i$.

For $y,z\in I_c$ and $s=s_c=3/4$, the bounds $|y-z|\le1/2$ and
$s+z-y\ge1/4$ hold. Restricting both integrals to $I_c$ proves
\eqref{eq:mass} with
$$
 \delta_c=e^{-3k_1/4}\min\{k_0/2,k_0^2/16\}.
$$

\proofstep{Decay of the oscillation}
Let $m_0$ and $M_0$ be the minimum and maximum of both components
on the base. Apply \eqref{eq:mass} to $g-m_0$ and $M_0-g$, using the
same constant in each component. All the values of $\mathcal U g$
at $s=s_c$ lie between
$$
 m_0+\delta_c\int_{I_c}(g_1-m_0)\,dz
 \quad\text{and}\quad
 M_0-\delta_c\int_{I_c}(M_0-g_1)\,dz.
$$
The difference between these bounds is
$(1-\delta_c|I_c|)(M_0-m_0)$. Decrease $\delta_c$ if necessary
so that $0<\theta=1-\delta_c|I_c|<1$. Restoring the forcing proves
\eqref{eq:osc}.

Choose $0<\beta<1$ such that $4^\beta\theta<1$. Dividing
\eqref{eq:osc} by $(\ell/4)^\beta$ gives
$$
 \frac{\operatorname{osc}(\ell/4)}{(\ell/4)^\beta}
 \le 4^\beta\theta\frac{\operatorname{osc}(\ell)}{\ell^\beta}
       +C_K \ell^{1-\beta}.
$$
For a fixed small $\ell_0$, both components of the
system are uniformly bounded on all bases with radii between
$\ell_0/4$ and $\ell_0$. Iterating from any such radius yields
$\operatorname{osc}(\ell)\le C_K \ell^\beta$ for all $0<\ell\le \ell_0$.

\proofstep{Passage to the graph}
To extend the bound to the whole cone of radius $\ell$, truncate
the cone at any time strictly below $T_0$. Compare both components
with the base maximum plus $C_K(t-T_0+\ell)$ and the base minimum
minus the same quantity. The oscillation in the whole cone is
therefore at most $\operatorname{osc}(\ell)+2C_K\ell$.

As $\ell$ tends to zero, the cones are nested and their oscillations
tend to zero. Both components thus have the same limit $V_T(x_0)$.
Taking $\ell=d$ gives the stated rate on the vertical line at $x_0$.

Finally, let $x,y\in K$ and suppose that $\ell=|x-y|>0$ is small.
The point $(y,T(x)-\ell)$ belongs to the cone of radius $\ell$ at
$x$. Its depth at $y$ is at most $(1+a_0)\ell$. Comparing the value
of $V_1$ at this point with each of the two limits gives
$|V_T(x)-V_T(y)|\le C_K\ell^\beta$.
\end{proof}

\subsection{A common limit for two slopes}

By Proposition~\ref{prop:rates}, the levels of $X_i$ near blow-up
are locally graphs over the $x$-axis. Their slopes are
$$
 R_i=-\frac{\partial_x X_i}{H_i},\qquad i=1,2.
$$
The comparison in the proof of the proposition gives
$|R_i|\le\Lambda^{-1}<1$ locally. Differentiating $P_iX_i=\N(t,S)$
in $x$ and $t$ yields
\begin{equation}\label{eq:slopetrans}
 P_iR_i=c_i(R_j-R_i)+\Theta_i,
\end{equation}
where
$$
 c_i=\N_S\frac{H_j}{H_i},\qquad
 \Theta_i=-\frac{\N_t}{H_i}R_i.
$$
Since $\N_t=O_K(S)$ and $q(p-1)=1$, the rates in \eqref{eq:rates}
give
$$
 c_i\asymp_K d^{-1},\qquad |\Theta_i|\le C_K d.
$$
Lemma~\ref{lem:cone} therefore applies to the slopes. The next
lemma identifies their limit and estimates their first derivatives.

\begin{lemma}\label{lem:tangent}
For each $K\Subset B$ there is a $\beta\in(0,1)$ such that
$T\in C^{1,\beta}(K)$ and
\begin{equation}\label{eq:slope-rate}
 |R_i(x,t)-T'(x)|+d\bigl(|\partial_x R_i|+|\partial_t R_i|\bigr)
 \le C_K d^\beta.
\end{equation}
\end{lemma}

\begin{proof}
Apply Lemma~\ref{lem:cone} on a slightly larger compact interval.
Denote the common H\"older continuous limit by $\alpha$.
By Proposition~\ref{prop:rates}, $S_t>0$ near the graph.
Thus \eqref{eq:divergence} gives a unique branch of each sufficiently
high velocity level there, and \eqref{eq:rates} gives
$T-E_M\asymp_K M^{1-p}$. On the level $t=E_M(x)$, implicit
differentiation gives
$$
 E_M'=-\frac{S_x}{S_t}
      =\frac{H_1R_1+H_2R_2}{H_1+H_2}.
$$
The last expression is a weighted average of the two slopes with
positive weights. Hence $E_M'\to\alpha$ locally uniformly. Since
$E_M\to T$ locally uniformly as well, it follows that $T'=\alpha$.

\Needspace{5\baselineskip}
\proofstep{A comparison estimate}
The two derivative estimates below use the same comparison
argument. Suppose that
$V_i,c_i,\upsilon_i,f_i$ are continuous and satisfy
$$
 P_iV_i=c_i(V_j-V_i)-\upsilon_iV_i+f_i
$$
in distributions, with $c_i,\upsilon_i\ge0$ and $|f_i|\le C d^{-1-\xi}$
for some $\xi>0$. For both equations, \eqref{eq:depth} gives
$$
 \mathcal V=M_{\xi}d^{-\xi},\qquad
 P_i\mathcal V\ge M_{\xi}\xi(1-a_0)d^{-1-\xi}.
$$
Take $M_{\xi}$ large enough that $P_i\mathcal V\ge |f_i|$ throughout the strip.
Increase $M_{\xi}$ if necessary so that $\mathcal V\ge|V_i|$ on a curve
of fixed small depth over a larger compact interval.

On each backward cone cut off at that curve the coefficients are
bounded. Integrate the inequalities for $\pm V_i-\mathcal V$ along the two
characteristics, using the diagonal integrating factors. Gronwall's
inequality applied to the positive parts yields $|V_i|\le\mathcal V$
throughout the cone.

\proofstep{A first estimate for the derivatives}
Put $Q_i=\partial_x^2 X_i/H_i$. Differentiating the equation for
$X_i$ twice with respect to $x$ gives
$$
 P_iQ_i=c_i(Q_j-Q_i)-\frac{\N_t}{H_i}Q_i
                 +\frac{\N_{SS}S_x^2}{H_i}.
$$
For $X_i\in C^2$ this identity holds in distributions, and all
terms on the right are continuous. The bounds
$$
 |S_x|\le C d^{-q-1},\qquad |\N_{SS}|\le C d^{q-1},
$$
follow from \eqref{eq:rates} and the bound on $R_i$. The last term in the
equation for $Q_i$ is therefore $O(d^{-2})$. Applying the comparison
estimate with $\xi=1$ gives $|Q_i|\le C/d$.

The identity $\partial_x H_i=\N_S S_x-\epsilon_i\partial_x^2 X_i$
then gives
$$
 |\partial_x^2 X_i|+|\partial_xH_i|\le C d^{-q-2},
 \qquad |\partial_x R_i|\le C/d.
$$
The formulas for the coefficients in \eqref{eq:slopetrans} now give
$$
 |\partial_x c_i|\le C d^{-2},\qquad
 |\partial_x\Theta_i|\le C.
$$

\proofstep{Improvement using the common limit}
Differentiate \eqref{eq:slopetrans} in $x$ to obtain
$$
 \begin{aligned}
 P_i(\partial_x R_i)
 &=c_i(\partial_x R_j-\partial_x R_i)\\
 &\quad +(\partial_x c_i)(R_j-R_i)+\partial_x\Theta_i.
 \end{aligned}
$$
The two slopes differ by at most $C d^\beta$ because they have
the same trace. Thus the second line is $O(d^{\beta-2})$.
The comparison estimate with $\xi=1-\beta$ yields
$|\partial_xR_i|\le C d^{\beta-1}$. Finally, \eqref{eq:slopetrans}
gives the same bound for $\partial_tR_i$, proving \eqref{eq:slope-rate}.
\end{proof}

\section{Equations on the velocity levels}\label{sec:hodograph}

Lemma~\ref{lem:tangent} gives the convergence of $E_M'$ to $T'$.
To study higher derivatives along the levels, it is convenient to
use a power of the velocity as the time coordinate. In these
coordinates the blow-up curve becomes the line $r=0$.

Throughout Sections~\ref{sec:hodograph}--\ref{sec:expansion},
assume that $\phi,\psi\in C^m(\Omega)$ with $m\ge2$. The expansion
through cubic order requires $m\ge3$.

\subsection{Velocity as a coordinate}

Let
$$
 v=u_t=\tfrac12(\phi+\psi),\qquad
 w=u_x=\tfrac12(\phi-\psi).
$$
Adding and subtracting the equations for $\phi$ and $\psi$ gives
\begin{equation}\label{sm:eq:vw}
 v_t-w_x=v^p-\nu(t)v,\qquad w_t=v_x.
\end{equation}

Fix a compact interval $J\Subset B$ containing $K$ in its interior.
By \eqref{eq:rates}, both $v$ and $v_t$ are positive in a strip below
the graph over $J$. In this strip,
$$
 v^{1-p}\asymp T(x)-t.
$$
Thus, for each fixed $x$, the quantity
$$
 r=v^{1-p}=v^{-1/q}
$$
decreases to zero as $t$ increases to $T(x)$. Its inverse is
$t=E(x,r)$, where $E(\cdot,r)=E_M$ for $M=2r^{-q}$.

On each level, set
$$
 \omega(x,r)=\frac{w(x,E(x,r))}{v(x,E(x,r))}.
$$
By the implicit function theorem, $E$ and $\omega$ are of class $C^m$
for all sufficiently small $r>0$. Their spatial derivatives are
taken at fixed $r$. Define
$$
 \eta=E_x,\qquad \kappa=r\omega_x.
$$

The chain rule gives
$$
 \partial_t=\frac{1}{E_r}\partial_r,\qquad
 \partial_x\big|_t=\partial_x\big|_r-\frac{\eta}{E_r}\partial_r.
$$
Since $v=r^{-q}$ and $w=r^{-q}\omega$, the identity $w_t=v_x$ becomes
$$
 \frac{r^{-q-1}}{E_r}(-q\omega+r\omega_r)
 =\frac{q\eta r^{-q-1}}{E_r}.
$$
It follows that
\begin{equation}\label{sm:eq:Zr}
 r\omega_r=q(\omega+\eta).
\end{equation}
Substitution into the formula for $w_x$ at fixed $t$ gives
$$
 r^{q+1}w_x=r\omega_x-\frac{q\eta^2}{E_r},
 \qquad r^{q+1}v_t=-\frac q{E_r}.
$$
As $pq=q+1$, the first equation of \eqref{sm:eq:vw} now reads
$$
 -\frac{q(1-\eta^2)}{E_r}-r\omega_x=1-r\nu(E).
$$

Since $r$ decreases with $t$, $E_r<0$. Also, $\eta=E_M'$ converges
uniformly to $T'$ on $J$, so $|\eta|<1$ for small $r$. Thus
\begin{equation}\label{sm:eq:F}
 \Delta=1-r\nu(E)+\kappa=-\frac{q(1-\eta^2)}{E_r}>0.
\end{equation}
Solving for $E_r$ yields
\begin{equation}\label{sm:eq:Er}
 E_r=F(E,\eta,\kappa,r),\qquad
 F(E,\eta,\kappa,r)=-\frac{q(1-\eta^2)}{\Delta}.
\end{equation}

Differentiation of \eqref{sm:eq:Er} in $x$ gives the equation for
$\eta$. The equation for $\kappa$ follows from
$\kappa_r=\omega_x+r\omega_{xr}$ and \eqref{sm:eq:Zr}. Together they read
\begin{equation}\label{sm:eq:hrkr}
 \begin{aligned}
  \eta_r&=F_{\eta}\eta_x+F_{\kappa}\kappa_x+F_E\eta,\\
  \kappa_r&=q\eta_x+\frac{q+1}{r}\kappa.
 \end{aligned}
\end{equation}
The four arguments of $F$ are independent when taking partial
derivatives. In particular,
\begin{equation}\label{sm:eq:Fhk}
 F_{\eta}=\frac{2q\eta}{\Delta},\qquad
 F_{\kappa}=\frac{q(1-\eta^2)}{\Delta^2}.
\end{equation}

\subsection{A first bound on the coefficients}

Both $\eta$ and $\kappa$ can be expressed in terms of the slopes
$R_1,R_2$ from Section~\ref{sec:profile}. Write
$$
 \widehat R_i(x,r)=R_i(x,E(x,r)),\qquad
 \varrho_1=1+\widehat R_1,\quad \varrho_2=1-\widehat R_2.
$$
On a velocity level, the identities $H_i(1-\epsilon_iR_i)=\N$
give $H_1=\N/\varrho_1$ and $H_2=\N/\varrho_2$. Hence
$$
 \eta=-\frac{S_x}{S_t}
 =\frac{\varrho_2\widehat R_1+\varrho_1\widehat R_2}{\varrho_1+\varrho_2}
 =\frac{\widehat R_1+\widehat R_2}{\varrho_1+\varrho_2}.
$$
Differentiation of $S(x,E(x,r))=2r^{-q}$ in $r$ also gives
$$
 E_r=-\frac{2q r^{-q-1}}{H_1+H_2}
     =-\frac{2q \varrho_1\varrho_2}{(1-r\nu(E))(\varrho_1+\varrho_2)}.
$$
Substituting this expression and $1-\eta^2=4\varrho_1\varrho_2/(\varrho_1+\varrho_2)^2$
into \eqref{sm:eq:F} determines $\kappa$. In terms of the slopes,
\begin{equation}\label{eq:slopes-algebra}
 \begin{aligned}
 \eta&=\frac{\widehat R_1+\widehat R_2}{2+\widehat R_1-\widehat R_2},\\
 \kappa&=(1-r\nu(E))\frac{\widehat R_2-\widehat R_1}
                              {2+\widehat R_1-\widehat R_2}.
 \end{aligned}
\end{equation}

Both slopes tend to $T'$, so the denominator stays bounded away
from zero and their difference controls $\kappa$. Differentiation
along a level gives
$$
 \partial_x\widehat R_i(x,r)
 =(\partial_x R_i+\eta\partial_t R_i)(x,E(x,r)).
$$
Since $r\asymp d$ by \eqref{eq:rates}, estimate \eqref{eq:slope-rate} gives,
for some $\beta\in(0,1)$,
\begin{equation}\label{eq:prelevel}
 |\eta-T'|+|\kappa|+r\bigl(|\eta_x|+|\kappa_x|\bigr)\le C r^\beta.
\end{equation}
Applying Lemma~\ref{lem:tangent} on a slightly larger compact
interval makes this estimate uniform on $J$. In particular, for
$x\in J$ and $0<r\le r_0$ with $r_0$ sufficiently small,
\begin{equation}\label{eq:strip-bounds}
 |\eta|\le\bar a<1,\qquad \tfrac12\le \Delta\le\tfrac32,\qquad
 C^{-1}\le -E_r\le C.
\end{equation}

The factor $1/r$ in the equation for $\kappa$ suggests introducing
$$
 s=-\log r.
$$
Then $\partial_s=-r\partial_r$, and the levels approach the graph
as $s\to+\infty$. The same letters denote the functions of $(x,s)$.
Equations~\eqref{sm:eq:Er} and \eqref{sm:eq:hrkr} take the form
\begin{equation}\label{sm:eq:system}
 \begin{aligned}
 E_s&=-rF,\\
 \eta_s+rF_{\eta}\eta_x+rF_{\kappa}\kappa_x&=-rF_E\eta,\\
 \kappa_s+qr\eta_x&=-(q+1)\kappa.
 \end{aligned}
\end{equation}
Set
$$
 Y=(\eta,\kappa)^{\mathsf T},\qquad U=(E,\eta,\kappa)^{\mathsf T}.
$$
With
$$
 \mathcal B(U,r)=\begin{pmatrix}F_\eta&F_\kappa\\q&0\end{pmatrix},
 \quad G(U,r)=\binom{-F_E\eta}{0},
 \quad \mathbf Q=\operatorname{diag}(0,q+1),
$$
the last two equations of \eqref{sm:eq:system} become
\begin{equation}\label{sm:eq:vector}
 Y_s+r\mathcal B Y_x=-\mathbf Q Y+rG.
\end{equation}

\subsection{Characteristic variables}\label{sec:projections}

To write \eqref{sm:eq:vector} along the two families of
characteristics, set
$$
 \mathbf e_\pm=(1,\ell_\pm),\qquad
 \ell_\pm=\frac{\pm1-\eta}{\Delta},\qquad
 \lambda_\pm=\frac{q(\eta\pm1)}{\Delta}.
$$
By \eqref{sm:eq:Fhk},
$$
 \mathbf e_\pm\mathcal B=\lambda_\pm\mathbf e_\pm,
 \qquad \ell_+-\ell_-=\frac{2}{\Delta}.
$$
It follows from \eqref{eq:strip-bounds} that the matrix with rows
$\mathbf e_+,\mathbf e_-$ and its inverse are uniformly bounded.

Put $\mathcal T_\pm=\partial_s+r\lambda_\pm\partial_x$.
The variation of the rows along the characteristics can be
estimated directly from \eqref{sm:eq:system}. The chain rule gives
$$
 \begin{aligned}
 |U_s|&\le C\bigl(|\kappa|+r+r|Y_x|\bigr),\\
 |\mathcal T_\pm\ell_\pm|&\le C\bigl(|U_s|+r+r|Y_x|\bigr).
 \end{aligned}
$$
Thus \eqref{eq:prelevel} implies
\begin{equation}\label{eq:weakrow}
 |U_s|+|\mathcal T_+\ell_+|+|\mathcal T_-\ell_-|\le C r^\beta.
\end{equation}

The same projection applies to $Y$ and its spatial derivatives.
Let $Z=(Z^{(1)},Z^{(2)})^{\mathsf T}$ and $\mathcal F$ be continuous
and suppose that
\begin{equation}\label{eq:linear}
 Z_s+r\mathcal B Z_x=-\mathbf Q Z+r\mathcal F.
\end{equation}
The projections $W_\pm=\mathbf e_\pm Z$ satisfy
$$
 \mathcal T_\pm W_\pm
 =-(q+1)\ell_\pm Z^{(2)}
   +(\mathcal T_\pm\ell_\pm)Z^{(2)}+r\mathbf e_\pm\mathcal F.
$$
The difference of the projections determines the second component.
Indeed,
$$
 Z^{(2)}=\frac{W_+-W_-}{\ell_+-\ell_-}
        =\frac{\Delta}{2}(W_+-W_-),
$$
so the projected equations take the form
\begin{equation}\label{eq:project}
 \begin{aligned}
 \mathcal T_\pm W_\pm
 &=a_\pm(W_\mp-W_\pm)
   +(\mathcal T_\pm\ell_\pm)Z^{(2)}+r\mathbf e_\pm\mathcal F,\\
 a_\pm&=\tfrac{q+1}{2}(1\mp\eta).
 \end{aligned}
\end{equation}
Both coefficients $a_\pm$ are positive by \eqref{eq:strip-bounds}.

At the highest order of differentiation, \eqref{eq:linear} need
only hold in distributions. The projection remains valid because
the rows are $C^1$ and first derivatives of continuous functions
act on compactly supported $C^1$ test functions by integration
by parts.

To apply Lemma~\ref{lem:cone}, it remains to express the transport
equations along the straight characteristics in the $(x,t)$ plane.

\Needspace{10\baselineskip}
\begin{lemma}[Change of characteristic parameter]\label{lem:pullback}
For $\epsilon\in\{-1,1\}$ we write $\mathcal T_\epsilon$ and
$\lambda_\epsilon$ for the quantities with that sign, and put
$D_\epsilon=\partial_t+\epsilon\partial_x$. For any function $W$
of $(x,s)$, let $\widetilde W(x,t)=W(x,s(x,t))$.

If $W$ and $f$ are continuous and $\mathcal T_\epsilon W=f$
in distributions, then
\begin{equation}\label{eq:pullback}
 D_\epsilon\widetilde W
 =\widetilde A_\epsilon\,\widetilde f,\qquad
 A_\epsilon=\frac{1-\epsilon\eta}{-rE_r}\asymp r^{-1}.
\end{equation}
In either set of coordinates the integral identity holds along
every characteristic.
\end{lemma}

\begin{proof}
Write $t(x,s)=E(x,e^{-s})$ and put
$$
 J_0=t_s=-rE_r>0,\qquad B_\epsilon=r\lambda_\epsilon.
$$
Since $t_x=\eta$, the definition of $A_\epsilon$ and \eqref{sm:eq:F}
give
$$
 A_\epsilon J_0=1-\epsilon t_x,\qquad
 B_\epsilon A_\epsilon=\epsilon.
$$
The bounds on $A_\epsilon$ follow from \eqref{eq:strip-bounds}.
Moreover,
$$
 \partial_s(A_\epsilon J_0)+\partial_x(B_\epsilon A_\epsilon J_0)
 =-\epsilon t_{xs}+\epsilon t_{sx}=0,
$$
because $t$ is of class $C^2$ even when $m=2$.

Let $\varphi$ be a smooth test function with compact support in
the physical strip. Test the equation for $W$ against
$$
 \zeta(x,s)=A_\epsilon J_0\,\varphi(x,t(x,s)).
$$
This $C^1$ test function is admissible by approximation. The
cancellation above gives
$$
 \zeta_s+\partial_x(B_\epsilon\zeta)
 =J_0(D_\epsilon\varphi)(x,t(x,s)).
$$
The change of variables $dx\,dt=J_0\,dx\,ds$ therefore yields
$$
 -\iint\widetilde W D_\epsilon\varphi\,dx\,dt
 =\iint\widetilde A_\epsilon\,\widetilde f\,\varphi\,dx\,dt.
$$
This proves \eqref{eq:pullback}.

By continuity, the integral identity holds along every straight
ray, as in Section~\ref{sec:profile}. Along such a ray,
$D_\epsilon s=\widetilde A_\epsilon>0$. Taking $s$ as parameter
gives $dx/ds=\epsilon/A_\epsilon=B_\epsilon$, which proves the
last assertion.
\end{proof}

\section{Spatial derivatives and their traces}\label{sec:trace}

Since $a_\pm>0$, the coupling in \eqref{eq:project} decreases
the larger component and increases the smaller one. It vanishes
when $W_+=W_-$. This sign property gives a comparison estimate
and hence uniform bounds for the spatial derivatives. At each
order, the oscillation estimate of Lemma~\ref{lem:cone} then gives
a common limit for the two characteristic variables on the graph.

Choose $[x_-,x_+]\Subset J$ containing $K$ in its interior and take
$c_0>\sup|\lambda_\pm|$ on the strip of \eqref{eq:strip-bounds}.
Decrease $r_0$ so that
$$
 K\subset(x_-+c_0r_0,x_+-c_0r_0).
$$
For $s\ge s_0=-\log r_0$, define
\begin{equation}\label{eq:intervals}
 I_s=[x_-+c_0(r_0-r),\,x_+-c_0(r_0-r)],\qquad r=e^{-s}.
\end{equation}
These intervals decrease with $s$ and all contain $K$. The endpoints
move inward with speed $c_0r$, whereas the characteristic speeds
have absolute value less than $c_0r$. Thus a characteristic followed
backwards from $I_s$ stays in $I_\tau$ for $s_0\le\tau\le s$.

For a vector $Z$, let $|Z|_s$ denote the largest of the sup norms
of its components on $I_s$.

\begin{lemma}[Comparison]\label{lem:comparison}
Let $W_\pm$ and $f_\pm$ be continuous in a neighbourhood of the
moving intervals. Suppose that
$$
 \mathcal T_\pm W_\pm=a_\pm(W_\mp-W_\pm)+f_\pm
$$
in distributions. Then, for $s_0\le s_1\le s$,
\begin{equation}\label{eq:comparison}
 |W|_s\le |W|_{s_1}+\int_{s_1}^s |f|_\tau\,d\tau.
\end{equation}
\end{lemma}

\begin{proof}
Let
$$
 M(s)=|W|_{s_1}+\int_{s_1}^s |f|_\tau\,d\tau,
 \qquad V_\pm=W_\pm-M(s).
$$
Then $V_\pm\le0$ on $I_{s_1}$ at time $s_1$. Subtracting the same
function from both components leaves their difference unchanged.
Consequently,
$$
 \mathcal T_\pm V_\pm+a_\pm V_\pm
 =a_\pm V_\mp+f_\pm-|f|_s\le a_\pm V_\mp.
$$
Lemma~\ref{lem:pullback} allows integration along both families
of characteristics, including those traced back from the moving
endpoints. Applying the integrating factor and taking positive
parts gives
$$
 |V^+|_s\le C\int_{s_1}^s|V^+|_\tau\,d\tau,
 \qquad V^+=(\max\{V_+,0\},\max\{V_-,0\}).
$$
Gronwall's inequality yields $V_\pm\le0$. Repeating the argument
for $-W$ gives the lower bound and proves~\eqref{eq:comparison}.
\end{proof}

\subsection{Uniform bounds up to the last derivative}

Let $n=m-1$ and put
$$
 Z_j=\partial_x^jY,\qquad 0\le j\le n.
$$
After $j$ differentiations of \eqref{sm:eq:vector} in $x$, the
equation for $Z_j$ has the form \eqref{eq:linear} with
$\mathcal F=\mathcal F^{[j]}$, where
\begin{equation}\label{eq:comm}
 \mathcal F^{[j]}=\partial_x^j G-\sum_{i=1}^j\binom ji
 (\partial_x^i\mathcal B)\partial_x^{j-i+1}Y.
\end{equation}
For $j=n$, both $Z_n$ and $\mathcal F^{[n]}$ are continuous.
The term of highest order has the distributional interpretation
$$
 \mathcal B\partial_x Z_n
 =\partial_x(\mathcal B Z_n)-\mathcal B_x Z_n.
$$
To justify the product rule, smooth $\mathcal B$ and $Y$ locally
in $x$ on a finite strip. Their spatial derivatives through order
$n$ converge uniformly on compact subsets, so the right-hand side
above converges in distributions. All spatial derivatives of $Y$
in \eqref{eq:comm} have order at most $j$.

The case $j=1$ requires a separate estimate because the product
$\mathcal B_xY_x$ can be quadratic in $Y_x$.

\begin{lemma}\label{sm:lem:base}
On the intervals $I_s$,
\begin{equation}\label{sm:eq:base}
 |U|_s+|U_x|_s\le C,\qquad |\kappa|_s\le Cr,
\end{equation}
and
\begin{equation}\label{eq:rowbound}
 |U_s|_s+|\mathcal T_+\ell_+|_s+|\mathcal T_-\ell_-|_s\le Cr.
\end{equation}
\end{lemma}

\begin{proof}
The comparison estimate bounds $Y_x$. Integration at fixed $x$
then gives the decay of $\kappa$.
\proofstep{The first spatial derivative}
Since $E_x=\eta$ and the coefficients are smooth on the range
specified by \eqref{eq:strip-bounds},
$$
 |\mathcal F^{[1]}|=|G_x-\mathcal B_xY_x|\le C(1+|Z_1|)^2.
$$
The factor $r$ multiplying $\mathcal F^{[1]}$ in
\eqref{eq:linear} combines with one power of $1+|Z_1|$.
By \eqref{eq:prelevel},
$$
 r(1+|Z_1|)\le C r^\beta,\qquad
 r|\mathcal F^{[1]}|\le C r^\beta(1+|Z_1|).
$$

Put $W_\pm=\mathbf e_\pm Z_1$. Since the matrix of the two rows
has a uniformly bounded inverse, $|Z_1|_s\le C|W|_s$.
Together with \eqref{eq:weakrow}, the preceding estimate bounds
the last two terms of \eqref{eq:project} by
$Cr^\beta(1+|W|_s)$. Lemma~\ref{lem:comparison} now gives
$$
 |W|_s\le |W|_{s_0}
   +C\int_{s_0}^s e^{-\beta\tau}(1+|W|_\tau)\,d\tau.
$$
The weight is integrable since $\beta>0$. Gronwall's inequality
therefore gives a uniform bound on $W$, and hence on $Y_x$.

\proofstep{Decay of $\kappa$}
Fix $x\in I_s$. The intervals are nested, so $x$ belongs to
$I_\tau$ for every $\tau\in[s_0,s]$. Integration of the last
equation in \eqref{sm:eq:system} at this point gives
$$
 \begin{aligned}
 \kappa(x,s)
 &=e^{-(q+1)(s-s_0)}\kappa(x,s_0)\\
 &\quad-q\int_{s_0}^s e^{-(q+1)(s-\tau)}e^{-\tau}
                      \eta_x(x,\tau)\,d\tau.
 \end{aligned}
$$
The first step gives a uniform bound on $\eta_x$. Since $q>0$,
$$
 \int_{s_0}^s e^{-(q+1)(s-\tau)}e^{-\tau}\,d\tau
 =e^{-s}\int_{s_0}^s e^{-q(s-\tau)}\,d\tau\le\frac{e^{-s}}q.
$$
The initial term also decays at least as fast as $r$. Thus
$|\kappa|_s\le Cr$, which completes \eqref{sm:eq:base}.
Substituting these bounds into the two inequalities preceding
\eqref{eq:weakrow} gives \eqref{eq:rowbound}.
\end{proof}

For $m=2$, Lemma~\ref{sm:lem:base} already bounds all the required
derivatives. For higher orders, proceed by induction. Let
$2\le j\le n$ and suppose that $Z_0,\ldots,Z_{j-1}$ are uniformly
bounded on $I_s$. Since $E_x=\eta$, the spatial derivatives of $E$
through order $j$ are also bounded.

In the $j$th spatial derivatives of $\mathcal B$ and $G$, the
terms involving $Z_j$ are linear in $Z_j$ with bounded coefficients.
Only the first and last terms in the sum in \eqref{eq:comm} can
involve $Z_j$. They contain $\mathcal B_x Z_j$ and
$(\partial_x^j\mathcal B)Y_x$, respectively. Lemma~\ref{sm:lem:base}
bounds both $\mathcal B_x$ and $Y_x$. The remaining terms involve
only lower derivatives. Hence
$$
 |\mathcal F^{[j]}|_s\le C_j(1+|Z_j|_s).
$$

Set $W_{j,\pm}=\mathbf e_\pm Z_j$. Applying \eqref{eq:comparison}
to \eqref{eq:project} and using \eqref{eq:rowbound} gives
$$
 |W_j|_s\le |W_j|_{s_0}
   +C_j\int_{s_0}^s e^{-\tau}(1+|W_j|_\tau)\,d\tau.
$$
Gronwall's inequality bounds $W_j$ uniformly. The bounded inverse
of the projection matrix gives the same bound for $Z_j$. This
completes the induction and proves
\begin{equation}\label{eq:uniform}
 \sup_{s\ge s_0}\sum_{j=0}^{n} |Z_j|_s<\infty.
\end{equation}

\subsection{Convergence of the highest derivative}

Estimate \eqref{eq:uniform} bounds $\partial_x^m E$ up to the
graph. At this order there is no further spatial derivative
available to control the oscillation. Lemma~\ref{lem:cone} gives
the required estimate directly for the projected variables.

\begin{lemma}\label{lem:trace}
For some $\gamma\in(0,1)$, the graph belongs to $C^{m,\gamma}(K)$ and
\begin{equation}\label{eq:quant-trace}
 \norm{\eta-T'}_{C^{m-1}(K)}+
 \norm{\kappa}_{C^{m-1}(K)}\le C_K r^\gamma.
\end{equation}
\end{lemma}

\begin{proof}
For each $j$, the limit of $\partial_x^j\eta$ will give the
derivative $T^{(j+1)}$.
\proofstep{A common trace for each pair}
The bound \eqref{eq:uniform} holds on any compact subinterval of
$B$ for all sufficiently large $s$. Apply it first on a larger
interval containing $K$ in its interior.

For $0\le j\le n$, let $W_{j,\pm}=\mathbf e_\pm Z_j$.
By \eqref{eq:comm}, \eqref{eq:project} and \eqref{eq:rowbound},
$$
 \mathcal T_\pm W_{j,\pm}
 =a_\pm(W_{j,\mp}-W_{j,\pm})+f_{j,\pm},
 \qquad |f_{j,\pm}|\le C_j r.
$$
This estimate also holds at $j=n$ because the forcing contains
no derivative of $Z_n$. By Lemma~\ref{lem:pullback}, the
equations in the original variables read
$$
 D_\pm\widetilde W_{j,\pm}
 =\widetilde{A_\pm a_\pm}
   (\widetilde W_{j,\mp}-\widetilde W_{j,\pm})
    +\widetilde{A_\pm f_{j,\pm}}.
$$
The change of parameter multiplies the coupling and the forcing by
the same factor $A_\pm\asymp r^{-1}$. Consequently,
$$
 A_\pm a_\pm\asymp r^{-1}\asymp d^{-1},\qquad
 A_\pm f_{j,\pm}=O(1).
$$
Since $D_-=P_1$ and $D_+=P_2$, all the assumptions of
Lemma~\ref{lem:cone} hold in a strip of sufficiently small depth.
For each $j$, the two components therefore have a common H\"older
continuous trace $L_j$.

Let $\gamma$ be the smallest of these finitely many exponents.
On the level $t=E(x,r)$ the depth is comparable to $r$, so
$$
 W_{j,\pm}=L_j+O_K(r^\gamma).
$$

\proofstep{Identification of the traces}
Taking the difference of the two projections gives
$$
 \partial_x^j\kappa=\frac{\Delta}{2}(W_{j,+}-W_{j,-})=O_K(r^\gamma).
$$
It follows that
$$
 \partial_x^j\eta=W_{j,+}-\ell_+\partial_x^j\kappa
                 =L_j+O_K(r^\gamma).
$$
By Lemma~\ref{lem:tangent}, $L_0=T'$. For $1\le j\le n$ and
$x,y\in K$, the fundamental theorem of calculus gives
$$
 \partial_x^{j-1}\eta(y,r)-\partial_x^{j-1}\eta(x,r)
 =\int_x^y\partial_x^j\eta(z,r)\,dz.
$$
Passing to the limit as $r\downarrow0$ by uniform convergence gives
$$
 L_{j-1}(y)-L_{j-1}(x)=\int_x^y L_j(z)\,dz.
$$
Thus $L_j=\partial_x^j T'$ successively for $j=1,\ldots,n$.
In particular, $T^{(m)}=L_n$ is H\"older continuous, and the
two estimates above give \eqref{eq:quant-trace}.
\end{proof}

\begin{proof}[Proof of Theorem~\ref{thm:main} for finite $m$]
By \eqref{eq:rates}, $E(\cdot,r)-T=O_K(r)$ in the sup norm.
Since $E_x=\eta$, Lemma~\ref{lem:trace} gives the derivative bounds
and hence
$$
 \norm{E(\cdot,r)-T}_{C^m(K)}\le C_K r^\gamma.
$$
This is the first estimate in \eqref{eq:higher-levels}.

For the leading term of the gap, recall that
$\Delta=1-r\nu(E)+\kappa$. The uniform $C^{m-1}(K)$ bound on $E$ and
\eqref{eq:quant-trace} give $\Delta=1+O_K(r^\gamma)$ in $C^{m-1}(K)$.
Substitution into \eqref{sm:eq:Er} with $b=q(1-(T')^2)$ yields
\begin{equation}\label{eq:rate-er}
 E_r=-b+O_K(r^\gamma)\qquad\text{in }C^{m-1}(K).
\end{equation}
Since $E(\cdot,0)=T$ and $E(\cdot,r_M)=E_M$, integration yields
$$
 \frac{T-E_M}{r_M}-b
 =-\frac{1}{r_M}\int_0^{r_M}(E_r(\cdot,r)+b)\,dr
 =O_K(r_M^\gamma)
$$
in $C^{m-1}(K)$. This proves the second estimate.
If $\phi$ and $\psi$ are smooth, the argument applies at every
finite order, so $T$ is smooth as well.
\end{proof}

\section{Spacing of the levels and the blow-up profile}\label{sec:expansion}

The leading term $b(x)r$ of $T-E(x,r)$ depends only on the slope
of the graph. The quadratic term also involves the curvature and
the damping. For $p\ge2$, the displacement along the levels enters
the expansion at or before cubic order.

Fix a compact interval $K\Subset B$. Choose $\gamma$ so that
\eqref{eq:quant-trace} and \eqref{eq:rate-er} hold on a slightly
larger interval, with
$$
 0<\gamma<\min\{1,q\}.
$$
For the cubic expansion in Theorem~\ref{thm:spacing}, take
$\gamma<q-1$ as well when $q>1$.

\subsection{The quadratic term and the curvature of the graph}

\begin{proof}[Proof of Theorem~\ref{thm:finite-main}]
The expansion of $E_r$ at fixed $x$ gives both the quadratic term
and the estimates needed to differentiate $S$ along the tangent.

\proofstep{Expansion of the level function}
The linear term in $\Delta=1-r\nu(E)+\kappa$ depends on the limit
of $\omega_x=\kappa/r$. Dividing the last equation of
\eqref{sm:eq:system} by $r=e^{-s}$ gives
$$
 (\omega_x)_s+q\omega_x=-q\eta_x .
$$
By \eqref{eq:quant-trace}, $\eta_x-T''=O_K(r^\gamma)$ in
$C^{m-2}(K)$. In this norm, variation of constants bounds
$\omega_x+T''$ by a constant times
$$
 e^{-q(s-s_0)}
 +\int_{s_0}^s e^{-q(s-\tau)}e^{-\gamma\tau}\,d\tau
 =O(e^{-\gamma s}),
$$
since $\gamma<q$. Thus $\kappa=-rT''+O_K(r^{1+\gamma})$.

Differentiating the first-order expansion
in \eqref{eq:higher-levels} with respect to $x$ gives
$$
 \eta=T'-rb'+O_K(r^{1+\gamma}).
$$
It follows that, still in $C^{m-2}(K)$,
$$
 \begin{aligned}
 \Delta&=1-rg_T+O_K(r^{1+\gamma}),\\
 q(1-\eta^2)&=b+2qrT'b'+O_K(r^{1+\gamma}).
 \end{aligned}
$$
In the quotient $q(1-\eta^2)/\Delta$, the coefficient of $r$ is
$bg_T+2qT'b'=2c$. Hence \eqref{sm:eq:Er} yields
\begin{equation}\label{eq:second-er}
 -E_r=b+2cr+O_K(r^{1+\gamma})\qquad\text{in }C^{m-2}(K).
\end{equation}
Integrating from $0$ to $r$ proves \eqref{eq:second}.

\proofstep{Differentiation along the tangent}
Fix $x_0\in K$ and put $b_0=b(x_0)$. At the points
$$
 x=x_0+\rho z,\qquad t=T(x_0)+\rho(\alpha z-1),
 \qquad \alpha=T'(x_0),
$$
Taylor's formula gives $d=T(x)-t=\rho+O_K(\rho^2)$ uniformly for
bounded $z$. Thus these points lie below the graph for small $\rho$.

Write $r=r(x,t)=u_t(x,t)^{1-p}$. Since $r\asymp_K d$ and
$b(x)=b_0+O_K(\rho)$, the estimates \eqref{eq:higher-levels},
\eqref{eq:second} and \eqref{eq:second-er} give
$$
 r=\frac{\rho}{b_0}+O_K(\rho^2),\qquad
 E_r=-b_0+O_K(\rho),\qquad
 \eta=\alpha+O_K(\rho).
$$
The second spatial derivative satisfies
$$
 E_{xx}(x,r)=T''(x_0)+O_K(\rho^\sigma).
$$
For $m=2$ this follows from \eqref{eq:quant-trace} and the
H\"older continuity of $T''$. For $m\ge3$, \eqref{eq:higher-levels}
gives $E_{xx}-T''=O_K(r)$, and $T''$ is locally Lipschitz.
Moreover, \eqref{sm:eq:hrkr} and \eqref{sm:eq:base} bound both
$\eta_r$ and $\kappa_r$, since $\kappa/r$ is bounded.
It follows from \eqref{sm:eq:Er} that $E_{xr}$ and $E_{rr}$ are
bounded as well.

Applying $L_\alpha$ to $E(x,r(x,t))=t$ with $\alpha$ fixed gives
$$
 \xi:=L_\alpha r=\frac{\alpha-\eta}{E_r}=O_K(\rho).
$$
A second differentiation gives
$$
 \begin{aligned}
 L_\alpha^2r
 &=-\frac{E_{xx}+2E_{xr}\xi+E_{rr}\xi^2}{E_r}\\
 &=\frac{T''(x_0)}{b_0}+O_K(\rho^\sigma).
 \end{aligned}
$$
Finally, $S=2r^{-q}$ gives
$$
 L_\alpha^2 S
 =2q(q+1)r^{-q-2}\xi^2-2qr^{-q-1}L_\alpha^2 r .
$$
After multiplication by $\rho^{q+1}$, the first term is $O_K(\rho)$.
The second gives $-2qb_0^qT''(x_0)+O_K(\rho^\sigma)$, which is
\eqref{eq:recovery} since $A(\alpha)=2b_0^q$.
\end{proof}

\subsection{The displacement on a velocity level}

The next term in $\kappa/r+T''$ can be read off from the second
spatial derivative of $\widehat u$. The three cases in
Theorem~\ref{thm:spacing} arise from integrating $r^{-q}$ near zero.

\begin{proof}[Proof of Theorem~\ref{thm:spacing}]
On the level $t=E(x,r)$, the identities $v=r^{-q}$ and
$w=r^{-q}\omega$ give
\begin{equation}\label{eq:udisplacement}
 \begin{aligned}
 \widehat u_r&=r^{-q}E_r,\\
 \widehat u_x&=r^{-q}(\omega+\eta),\\
 \widehat u_{xx}&=r^{-q}(\kappa/r+\eta_x).
 \end{aligned}
\end{equation}

\proofstep{Integration of the displacement}
The first identity and \eqref{eq:rate-er} give, in $C^{m-1}(K)$,
$$
 \widehat u_r=-br^{-q}+O_K(r^{\gamma-q}).
$$
If $q>1$, integration from a fixed positive level gives
$$
 \widehat u=\frac{b}{q-1}r^{1-q}+O_K(r^{1-q+\gamma}).
$$
The remainder includes the bounded constant of integration because
$\gamma<q-1$.

If $q=1$, subtracting the logarithmic term gives
$$
 \partial_r\bigl(\widehat u-b\log(1/r)\bigr)
       =\frac{E_r+b}{r}=O_K(r^{\gamma-1}).
$$
Since the right-hand side is integrable at zero, the finite part
$h$ exists and
$$
 \widehat u=b\log(1/r)+h+O_K(r^\gamma).
$$

If $0<q<1$, the bound $\norm{\widehat u_r}_{C^{m-1}(K)}\le Cr^{-q}$
is integrable at zero. Thus $\widehat u(\cdot,r)$ converges in
$C^{m-1}(K)$ to a trace $u_T$. Integration from $0$ to $r$ gives
$$
 \widehat u=u_T+\frac{b}{q-1}r^{1-q}+O_K(r^{1-q+\gamma}),
 \qquad u_T(x)=\lim_{t\uparrow T(x)}u(x,t).
$$

\proofstep{The next term in the denominator}
Set $\mathcal E=\omega_x+T''$. Since the calculation involves
two spatial derivatives of $\widehat u$, the remaining estimates
are in $C^{m-3}(K)$.
Equations~\eqref{sm:eq:hrkr} and \eqref{eq:higher-levels} give
$$
 r\mathcal E_r-q\mathcal E=q(\eta_x-T'')=-qrb''+O_K(r^{1+\gamma}).
$$
The homogeneous solutions are $C(x)r^q$. When $q=1$, their power
of $r$ coincides with that of the leading term on the right. This
explains the logarithm in the level expansion.

The last identity in \eqref{eq:udisplacement} gives
$$
 \mathcal E=r^q\widehat u_{xx}+T''-\eta_x,
 \qquad T''-\eta_x=rb''+O_K(r^{1+\gamma}).
$$
Substitution of the three expansions from the first step yields
\begin{equation}\label{eq:Zspacing}
 \mathcal E=\begin{cases}
 \dfrac{q}{q-1}rb''+O_K(r^{1+\gamma}),&q>1,\\[6pt]
 r\bigl[b''\log(1/r)+h''+b''\bigr]+O_K(r^{1+\gamma}),&q=1,\\[4pt]
 r^q u_T''+\dfrac{q}{q-1}rb''+O_K(r^{1+\gamma}),&0<q<1 .
 \end{cases}
\end{equation}

\proofstep{Integration of the level equation}
In all three cases $\mathcal E=O_K(r^\gamma)$. The spatial
derivative of \eqref{eq:second} and Taylor's formula for $\nu(E)$
at $T$ give
$$
 \begin{aligned}
 \eta&=T'-rb'-r^2c'+O_K(r^{2+\gamma}),\\
 \Delta&=1-rg_T+r\mathcal E+r^2b\nu'(T)+O_K(r^3).
 \end{aligned}
$$
In the expansion of $\Delta^{-1}$, products of $r\mathcal E$ with terms of order
$r$ are $O_K(r^{2+\gamma})$. Thus
$$
 \Delta^{-1}=1+rg_T-r\mathcal E+r^2\bigl(g_T^2-b\nu'(T)\bigr)
            +O_K(r^{2+\gamma}).
$$
Multiplying by $q(1-\eta^2)$ and using $2c=bg_T+2qT'b'$ gives
\begin{equation}\label{eq:third-er}
 -E_r=b+2cr-br\mathcal E+r^2\mathcal P+O_K(r^{2+\gamma}).
\end{equation}

For $q\ne1$, the coefficient of $r^2$ in \eqref{eq:third-er} is
$\mathcal P-qbb''/(q-1)$ by \eqref{eq:Zspacing}. When $q<1$,
there is also a term $-bu_T''r^{q+1}$. Its integral is
$$
 -\frac{b u_T''}{q+2}\,r^{q+2}.
$$
This proves the two expansions for $p\ne2$.

For $q=1$, the contribution of $-br\mathcal E$ to the integral of
\eqref{eq:third-er} involves
$$
 \int_0^r z^2\log(1/z)\,dz
 =\frac{r^3}{3}\log(1/r)+\frac{r^3}{9}.
$$
The last term contributes $-bb''/9$ to $k$. The term $rb''$ in
$\mathcal E$ contributes a further $-bb''/3$. Adding the contributions
from $\mathcal P$ and $h''$ gives
$$
 k=\frac{\mathcal P-bh''}{3}-\frac{4}{9}bb''.
$$
This proves \eqref{eq:cubic} for $p=2$ and completes the proof.
\end{proof}

\begin{remark}
At a horizontal tangent, \eqref{eq:second} reduces to
$$
 T-E_M=qr_M+\frac q2\left(\frac{\mu}{1+T}+T''\right)r_M^2+o(r_M^2).
$$
For a spatially homogeneous solution $u(x,t)=\bar u(t)$, the velocity
$\bar v=\bar u'$ satisfies $\bar v'=\bar v^p-\nu(t)\bar v$. Hence $E_r=-q/(1-r\nu(E))$,
which gives the same expansion with $T''=0$.
For every $p>1$, the cubic coefficient is positive if $\mu>0$.
Indeed, $b$ is constant, and the traces $h$ and $u_T$, when
defined, are independent of $x$. Thus \eqref{eq:cubic} gives
$$
 3k=q\nu(T)^2-q^2\nu'(T)>0 .
$$
If $\mu=0$, then $T-E_M=qr_M$ exactly.
\end{remark}

\subsection{The rescaled Riemann variables}\label{sec:profile-limit}

The expansion of $E$ also gives the blow-up profile on the scale
of the distance to the graph. Fix $x_0\in K$, let $T_0=T(x_0)$
and $\alpha=T'(x_0)$, and write
$$
 X_{i,\rho}(y,\tau)=\rho^q X_i(x_0+\rho y,T_0+\rho\tau),
 \qquad S_\rho=X_{1,\rho}+X_{2,\rho}.
$$
For $\tau<\alpha y$ the profiles associated with the tangent line are
$$
 \mathcal S_\alpha=A(\alpha)(\alpha y-\tau)^{-q},\qquad
 \mathcal X_{i,\alpha}=\tfrac12(1+\epsilon_i\alpha)\mathcal S_\alpha.
$$
The sum $S_\rho$ and the derivatives of both components converge
at rate $O(\rho)$. The values of the individual components may
converge more slowly.

\begin{proposition}\label{prop:moving-centre}
Fix $0<\delta<L$ and take all norms below on the set
$$
 \mathcal K_\alpha
 =\{(y,\tau):\max(|y|,|\tau|)\le L,\ \alpha y-\tau\ge\delta\}.
$$
For $m\ge2$, the following estimates hold uniformly for $x_0\in K$
and small $\rho>0$.
\begin{equation}\label{eq:sharp-decay}
 \norm{S_\rho-\mathcal S_\alpha}_{C^m}
 +\sum_{i=1}^2\norm{\nabla_{y,\tau}(X_{i,\rho}-\mathcal X_{i,\alpha})}_{C^{m-1}}
 \le C\rho .
\end{equation}
For the values of the components,
\begin{equation}\label{eq:component-rate}
 \norm{X_{i,\rho}-\mathcal X_{i,\alpha}}_{C^0}
 \le C\begin{cases}
 \rho,&1<p<2,\\
 \rho\log(1/\rho),&p=2,\\
 \rho^q,&p>2 .
 \end{cases}
\end{equation}
In particular, if $x_n\to x_\infty\in B$ and $\rho_n\downarrow0$,
the rescaled components centred at $(x_n,T(x_n))$ converge to
$\mathcal X_{i,T'(x_\infty)}$ in
$C^m_{\loc}(\{\tau<T'(x_\infty)y\})$.
\end{proposition}

\begin{proof}
Inverting the rescaled level function gives the sum $S_\rho$.
The equations for $X_i$ then give estimates for each component.

\proofstep{Estimates in the level coordinates}
For a function $V$ of $(x,r)$, write
$$
 V^{[\rho]}(y,z)=V(x_0+\rho y,\rho z).
$$
On any fixed rectangle $|y|\le L$, $0<z_-\le z\le z_+$, the
rescaled vector satisfies
\begin{equation}\label{eq:scaled-U}
 U^{[\rho]}=(T_0,\alpha,0)^{\mathsf T}+O(\rho)
 \qquad\text{in }C^{m-1}.
\end{equation}
The estimate for the values follows from \eqref{eq:higher-levels},
\eqref{sm:eq:base} and the local Lipschitz continuity of $T'$.
For $1\le j\le m-1$, the pure $y$ derivatives are $O(\rho^j)$
by \eqref{eq:uniform} and $E_x=\eta$.

In the new variables, with the superscript $[\rho]$ omitted,
\eqref{sm:eq:Er} and \eqref{sm:eq:hrkr} become
$$
 \begin{aligned}
 E_z&=\rho F,\\
 \eta_z&=F_\eta\eta_y+F_\kappa\kappa_y+\rho F_E\eta,\\
 \kappa_z&=q\eta_y+(q+1)\kappa/z .
 \end{aligned}
$$
The coefficients are evaluated at $(U^{[\rho]},\rho z)$.
Differentiate these identities at most $m-2$ times. Each term on
the right contains a factor $\rho$, a derivative of $Y$, or $\kappa$
itself. All derivatives on the right involve fewer differentiations
in $z$ than the one on the left. Induction on that number proves
\eqref{eq:scaled-U}.

\proofstep{Inversion of the rescaled level function}
Put $b_0=b(x_0)$. Taylor's theorem and \eqref{eq:second} give
$$
 \frac{E^{[\rho]}-T_0}{\rho}
   =\alpha y-b_0z+\rho G_\rho(y,z),\qquad |G_\rho|\le C.
$$
The gradient of the left-hand side is
$(\eta^{[\rho]},F^{[\rho]})$. By \eqref{eq:scaled-U}, it differs
from $(\alpha,-b_0)$ by $O(\rho)$ in $C^{m-1}$. Thus
$\norm{G_\rho}_{C^m}\le C$.

The inverse of the affine part is
$$
 z_0=\frac{\alpha y-\tau}{b_0}.
$$
For $(y,\tau)\in\mathcal K_\alpha$, the values of $z_0$ lie in a
fixed compact subinterval of $(0,\infty)$, independently of $x_0$.
Choose $z_-$ and $z_+$ so that this subinterval lies strictly inside
$(z_-,z_+)$. For sufficiently small $\rho$ this gives
$$
 \frac{E^{[\rho]}(y,z_+)-T_0}{\rho}
 <\tau<
 \frac{E^{[\rho]}(y,z_-)-T_0}{\rho}.
$$
The derivative of the rescaled level function with respect to $z$
is negative and bounded away from zero by \eqref{eq:strip-bounds}.
Thus the inverse
$$
 z_\rho=\frac{r(x_0+\rho y,T_0+\rho\tau)}{\rho}
$$
is well defined on $\mathcal K_\alpha$. Successive implicit
differentiation bounds its derivatives through order $m$ uniformly.
The identity
$$
 z_\rho-z_0=\frac{\rho}{b_0}G_\rho(y,z_\rho)
$$
now shows that $z_\rho=z_0+O(\rho)$ in $C^m$. Since
$S_\rho=2z_\rho^{-q}$ and $\mathcal S_\alpha=2z_0^{-q}$, this
proves the estimate for the sum.

\proofstep{Derivatives of the components}
On each level \eqref{eq:slopes-algebra} gives
$$
 1-\epsilon_i\widehat R_i
   =\frac{(1-r\nu(E))(1-\epsilon_i\eta)}{\Delta}.
$$
By \eqref{eq:scaled-U}, substitution of $z=z_\rho(y,\tau)$ gives
$R_i=\alpha+O(\rho)$ in $C^{m-1}$ at the rescaled points
$(x,t)=(x_0+\rho y,T_0+\rho\tau)$. The equations for $X_i$ give
$$
 \partial_\tau X_{i,\rho}
 =\frac{z_\rho^{-q-1}-\rho\nu(t)z_\rho^{-q}}{1-\epsilon_iR_i},
 \qquad
 \partial_y X_{i,\rho}=-R_i\,\partial_\tau X_{i,\rho}.
$$
The denominators stay bounded away from zero. Since $b_0=q(1-\alpha^2)$,
$$
 \frac{z_0^{-q-1}}{1-\epsilon_i\alpha}
 =\partial_\tau\mathcal X_{i,\alpha},
 \qquad
 -\alpha\,\partial_\tau\mathcal X_{i,\alpha}
 =\partial_y\mathcal X_{i,\alpha}.
$$
The errors in both derivatives are therefore $O(\rho)$ in $C^{m-1}$.
This proves \eqref{eq:sharp-decay}.

\proofstep{Values of the components}
The identity $\widehat u_x=u_x+\eta u_t$ on the level gives
$$
 X_i(x,E(x,r))=\tfrac12(1+\epsilon_i\eta)S(x,E(x,r))
                      -\epsilon_i\widehat u_x(x,r).
$$
After rescaling, the first term differs from $\mathcal X_{i,\alpha}$
by $O(\rho)$. For the second term, \eqref{eq:rate-er} bounds
$E_{xr}$ uniformly. Integrating $\widehat u_{xr}=r^{-q}E_{xr}$
from a fixed positive level $r_0$ gives
$$
 |\widehat u_x(x,r)|\le C\left(1+\int_r^{r_0}z^{-q}\,dz\right).
$$
Multiplication by $\rho^q$ and the bounds $z_-\rho\le r\le z_+\rho$
give \eqref{eq:component-rate}.

Finally, when the centres vary, each compact subset of the limiting
half-plane lies in $\mathcal K_{T'(x_n)}$ for suitable fixed
$L,\delta$ and all large $n$. The profiles and their derivatives
depend continuously on the slope there. This proves the stated
convergence.
\end{proof}

Each component profile depends only on $\alpha y-\tau$, so its
derivative in the direction $\partial_y+\alpha\partial_\tau$
vanishes. On the line $\tau=\alpha y-1$, \eqref{eq:sharp-decay}
therefore gives
$$
 \rho^{q+j}|L_\alpha^jX_i|\le C\rho,\qquad 1\le j\le m,
$$
for bounded $y$. For the second tangential derivative of the sum,
\eqref{eq:recovery} identifies the leading coefficient.

\begin{remark}
For $p>2$, take $u(x,t)=ax+\bar u(t)$ with $a\ne0$ and $\bar u'(0)$ large
enough that $\bar v=\bar u'$ satisfies $\bar v'=\bar v^p-\nu \bar v\ge \bar v^p/2$.
The graph is horizontal, so the two limiting profiles coincide.
Since
$$
 X_{1,\rho}-X_{2,\rho}=2a\rho^q,
$$
the power $\rho^q$ in \eqref{eq:component-rate} cannot be improved
in general.

For $p=2$ and $m\ge3$, the finite part in Theorem~\ref{thm:spacing}
gives $\widehat u_x=b'\log(1/r)+O(1)$. At $(y,\tau)=(0,-1)$,
$$
 X_{i,\rho}-\mathcal X_{i,\alpha}
 =-\epsilon_i b'(x_0)\rho\log(1/\rho)+O(\rho).
$$
Thus the logarithmic rate is attained at any centre with $b'(x_0)\ne0$.
\end{remark}

\section{Analyticity of the curve and the levels}\label{sec:analytic}

Suppose that $\phi$ and $\psi$ are real analytic. For fixed small
$r>0$, the implicit function theorem gives analyticity of $E(\cdot,r)$
since $v_t>0$ on the level. To obtain a common radius of analyticity
as $r\downarrow0$, it remains to control the dependence of the bounds
in Section~\ref{sec:trace} on the order of differentiation.

\begin{proof}[Proof of the analytic assertion of Theorem~\ref{thm:main}]
Fix a compact interval $K_1\Subset B$ containing $K$ in its
interior. Choose the intervals $I_s$ in \eqref{eq:intervals} to
contain $K_1$ for every $s\ge s_0$.

\proofstep{Bounds for the Taylor coefficients}
For $j\ge1$, use the rows of Section~\ref{sec:projections} to define
$$
 V_{j,\pm}=\mathbf e_\pm\frac{\partial_x^jY}{j!},
 \qquad w_j=\frac{1}{(j+1)^2}.
$$
These weights satisfy a convolution estimate. Indeed,
$w_{j-i}\le4w_j$ for $i\le j/2$. Symmetry and the convergence of
$\sum_{i\ge1} w_i$ give
\begin{equation}\label{eq:conv}
 \sum_{i=1}^{j-1}w_iw_{j-i}\le C_w w_j \qquad (j\ge2).
\end{equation}

Let $B_0\ge1$ be a constant and let $\mathcal A(s)\ge1$ be an
increasing function to be chosen below. Put
$$
 B_j(s)=B_0\,\mathcal A(s)^{j-1}w_j .
$$
The aim is to choose $\mathcal A$ bounded on $[s_0,\infty)$
so that
\begin{equation}\label{eq:analyticbounds}
 |V_{j,\pm}(x,s)|<B_j(s)
 \qquad (x\in I_s,\ s\ge s_0,\ j\ge1).
\end{equation}

Since $B_1=B_0/4$, Lemma~\ref{sm:lem:base} gives this estimate at
order one on the whole strip for sufficiently large $B_0$. At
$s=s_0$, the functions $E$ and $Y$ are analytic on a
neighbourhood of $I_{s_0}$. The factorial bounds on this compact
interval give \eqref{eq:analyticbounds} at all orders initially,
provided $\mathcal A(s_0)$ is sufficiently large.

\proofstep{Derivatives of the coefficients}
Fix $N\ge2$. Consider an interval of time on which the bounds in
\eqref{eq:analyticbounds} hold through order $N$, allowing equality.
The matrix with rows $\mathbf e_+$ and $\mathbf e_-$ has a uniformly
bounded inverse. It follows that
$$
 \frac{|\partial_x^jU|}{j!}\le C_0 B_j(s)
 \qquad (1\le j\le N).
$$
For the first component this follows from $E_x=\eta$ and, for $j\ge2$,
from
$$
 \frac{|\partial_x^j E|}{j!}
 =\frac{1}{j}\frac{|\partial_x^{j-1}\eta|}{(j-1)!},
 \qquad \frac{B_{j-1}}{j}\le2B_j .
$$
The constants in the following estimates are independent of $N$
and $\mathcal A$.

Take $\Phi=\mathcal B$ or $\Phi=G$. Since $1+E\ge1$ and $\Delta\ge1/2$ on
the real strip, these rational functions are analytic on a fixed
neighbourhood of the compact closure of the range of $(U,r)$.
Thus, for some $A_0,R_0>0$,
$$
 \frac{\|\partial_U^n\Phi\|}{n!}\le A_0 R_0^{-n},
$$
where the norm is the operator norm of an $n$-linear map.

To estimate $\partial_x^j\Phi$, expand $\Phi(U(x+h,s),r)$ about $U(x,s)$.
The term of degree $n$ in the increment of $U$ contributes to the
coefficient of $h^j$ through the ordered sums $i_1+\cdots+i_n=j$,
with $i_k\ge1$. Repeated use of \eqref{eq:conv} gives
$$
 \sum_{\substack{i_1+\cdots+i_n=j\\ i_1,\ldots,i_n\ge1}}
 w_{i_1}\cdots w_{i_n}\le C_w^{n-1}w_j .
$$
The product of the corresponding powers of $\mathcal A$ is
$\mathcal A^{j-n}$. Hence, for $1\le j\le N$,
\begin{equation}\label{eq:analyticcomp}
 \frac{|\partial_x^j\Phi|}{j!}
 \le \frac{A_0 C_0}{R_0} B_j
 \sum_{n=1}^{j}
 \left(\frac{C_0B_0 C_w}{R_0\mathcal A(s)}\right)^{n-1}
 \le C B_j .
\end{equation}
The last inequality holds after increasing $\mathcal A(s_0)$, if
necessary, so that the ratio of the geometric sum is at most $1/2$.

\proofstep{Propagation along the characteristics}
In the sum in \eqref{eq:comm}, division by $j!$ leaves one extra
factor $j-i+1$ from the derivative of $Y$. By
\eqref{eq:analyticcomp} and \eqref{eq:conv},
$$
 \begin{aligned}
 &\frac{1}{j!}\left|
 \sum_{i=1}^j\binom ji
 (\partial_x^i\mathcal B)\,\partial_x^{j-i+1}Y\right|\\
 &\qquad\le C B_0^2\mathcal A^{j-1}
       \sum_{i=1}^j(j-i+1)w_iw_{j-i+1}\\
 &\qquad\le C B_0 j B_j .
 \end{aligned}
$$
Applying \eqref{eq:project} to $Z_j/j!$ and using
\eqref{eq:rowbound} gives
$$
 \begin{aligned}
 \mathcal T_\pm V_{j,\pm}
   &=a_\pm(V_{j,\mp}-V_{j,\pm})+f_{j,\pm},\\
 |f_{j,\pm}|&\le C_1 e^{-s}(1+B_0)j B_j .
 \end{aligned}
$$
For $j\ge2$, the factor $j$ on the right is at most $2(j-1)$.
Since $B_j$ contains $\mathcal A^{j-1}$, choose
$$
 \frac{\mathcal A'(s)}{\mathcal A(s)}
 =C_2(1+B_0)e^{-s},\qquad C_2>2C_1 .
$$
This gives $B_j'>|f_{j,\pm}|$ for every $2\le j\le N$ as long as
the proposed bounds hold.

Suppose that equality first occurs in \eqref{eq:analyticbounds}
at $s_1>s_0$ among the orders $j\le N$. Such a first time exists
if any bound fails, by continuity of the finitely many maxima on
$I_s$. The bound at order one is strict, so equality must occur
at some $2\le j\le N$. For the pair $V_j=(V_{j,+},V_{j,-})$,
Lemma~\ref{lem:comparison} then gives
$$
 \begin{aligned}
 |V_j|_{s_1}
 &\le |V_j|_{s_0}+\int_{s_0}^{s_1}|f_j|_\tau\,d\tau\\
 &< B_j(s_0)+\int_{s_0}^{s_1} B_j'(\tau)\,d\tau=B_j(s_1),
 \end{aligned}
$$
a contradiction. Thus \eqref{eq:analyticbounds} holds at every
order with the same function $\mathcal A$. Integration gives
$$
 \mathcal A(s)\le\mathcal A(s_0)
       \exp\bigl(C_2(1+B_0)r_0\bigr).
$$

\proofstep{A common complex neighbourhood}
The bounds just proved and the identity $E_x=\eta$ yield constants
$C,R>0$ such that
$$
 \sup_{s\ge s_0}\norm{\partial_x^j U(\cdot,s)}_{L^\infty(K_1)}
       \le C R^j j! \qquad (j\ge0).
$$
For each fixed $j$, Lemma~\ref{lem:trace} and
\eqref{eq:higher-levels} give uniform convergence on $K_1$ of
$\partial_x^jU$ to $\partial_x^j(T,T',0)^{\mathsf T}$. The limit
satisfies the same factorial bounds.
Choose a radius $0<\delta<1/(2R)$ smaller than the distance from
$K$ to the endpoints of $K_1$. Taylor's theorem gives holomorphic
extensions to the discs of radius $\delta$ centred at points of $K$.
The extensions agree on overlaps by the identity theorem.
The $j$th term of each series is bounded by $C2^{-j}$ uniformly
in the centre and in $s$. Termwise convergence therefore gives
$$
 U(\cdot,s)\longrightarrow (T,T',0)^{\mathsf T}
$$
uniformly on a fixed complex neighbourhood of $K$. The Taylor
coefficients are continuous in $s$. Local uniform convergence of
the series and their spatial derivatives on smaller discs gives
joint continuity in the complex variable and $s$.

Shrink the neighbourhood so that $1+T$ stays away from zero.
Then $\Delta\to1$ and $F\to-b$ uniformly. On each smaller neighbourhood
Cauchy's estimates also give convergence of every fixed spatial
derivative. For sufficiently small $r$, the identity
$$
 T-E(\cdot,r)=-\int_0^r F(\cdot,z)\,dz
$$
extends to this neighbourhood by the identity theorem, since the
integrand is uniformly bounded and the integral converges uniformly.
Dividing by $r$ gives $(T-E(\cdot,r))/r\to b$ uniformly, as required.
\end{proof}

\begin{corollary}\label{cor:holomorphic}
For analytic solutions the expansions of the gap in
Theorems~\ref{thm:finite-main} and~\ref{thm:spacing} hold uniformly
on a common complex neighbourhood of $K$ in the $x$ variable,
with holomorphic coefficients.
\end{corollary}

\begin{proof}
Choose a smaller neighbourhood on which $U$, $U_x$ and $\Delta^{-1}$
are uniformly bounded for all sufficiently small $r$. On each
finite $s$-interval, the integral form of \eqref{sm:eq:system}
extends there by holomorphic continuation. The first two equations
give $E_s,\eta_s=O(r)$, while variation of constants in the third
gives $\kappa=O(r)$. Integration in $s$ and substitution into
\eqref{sm:eq:Er} yield
$$
 E-T=O(r),\qquad \eta-T'=O(r),\qquad E_r+b=O(r).
$$
Cauchy's estimates give the same bounds for each fixed spatial
derivative on smaller neighbourhoods.

The function $\mathcal E=\kappa/r+T''$ satisfies
$$
 \mathcal E_s+q\mathcal E=-q(\eta_x-T'')=O(r).
$$
For $\gamma$ as in Section~\ref{sec:expansion}, the inequalities
$\gamma<1$ and $\gamma<q$ give $\mathcal E=O(r^\gamma)$.
Integrating $E_r+b=O(r)$ and differentiating in $x$ also give
$$
 \eta=T'-rb'+O(r^2).
$$
Substitution in \eqref{sm:eq:Er} yields \eqref{eq:second-er} on
the complex neighbourhood, and integration gives the quadratic
expansion.

To reach cubic order, fix a small $r_1>0$. The displacement on this
level is analytic since $u_t$ and $u_x$ are analytic. After a
further restriction of the neighbourhood, the identity
$$
 \widehat u(\cdot,r)=\widehat u(\cdot,r_1)
       +\int_{r_1}^r z^{-q}E_r(\cdot,z)\,dz
$$
defines a holomorphic extension for every $0<r\le r_1$.
The estimates in the proof of Theorem~\ref{thm:spacing} now hold
uniformly there. The limits defining $h$ for $q=1$
and $u_T$ for $q<1$ are uniform limits of holomorphic functions.

Cauchy's estimates justify the two spatial differentiations in
\eqref{eq:Zspacing} on a smaller neighbourhood. The expansion of $\Delta^{-1}$
and the integration of \eqref{eq:third-er} give the cubic terms.
\end{proof}

\section{Application to the Cauchy problem}\label{sec:cauchy}

\subsection{Conditions on the initial data}

The conditions below ensure that the velocity $u_t$ in
\eqref{eq:pde-intro} stays positive until it blows up along a
spacelike curve. Positivity keeps the source smooth for every
real $p>1$.

Fix $R^*,T^*>0$ and set
$$
 B_{R^*}=(-R^*,R^*),\qquad \mathcal I=[-R^*-T^*,R^*+T^*].
$$
For $x\in B_{R^*}$ and $0\le t\le T^*$, the backward cone of $(x,t)$
meets the initial line in $\mathcal I$. Thus the velocity depends only on
the values on $\mathcal I$ of the initial Riemann variables
$$
 f=u_1+u_0',\qquad g=u_1-u_0'.
$$
Conversely, $f$ and $g$ determine $u_1=(f+g)/2$ and $u_0'=(f-g)/2$,
hence $u_0$ up to an additive constant.

Write
$$
 \underline f=\min_{\mathcal I} f,\qquad \underline g=\min_{\mathcal I} g,\qquad
 \Gamma=\underline f+\underline g .
$$
To bound the blow-up time from above, compare $S=2u_t$ with the
solution of
$$
 y'=2^{1-p}y^p-\mu y,\qquad y(0)=\Gamma.
$$
If $\Gamma>2\mu^q$, this solution increases to infinity at time
\begin{equation}\label{eq:odeT}
\begin{aligned}
 T_1=T_1(\Gamma)
   &=\int_\Gamma^\infty\frac{dz}{2^{1-p}z^p-\mu z}\\
   &=\begin{cases}
     \displaystyle-\frac{\log(1-\mu 2^{p-1}\Gamma^{1-p})}{(p-1)\mu},
          &\mu>0,\\[6pt]
     \displaystyle\frac{2^{p-1}\Gamma^{1-p}}{p-1},&\mu=0 .
     \end{cases}
\end{aligned}
\end{equation}
For $\mu>0$, this comparison time appears in
\cite[proof of Lemma~2.1]{BHKSZ}.

\begin{theorem}[Large-data blow-up]\label{thm:application}
Let $p>1$, $\mu\ge0$ and $f,g\in C^m(\mathcal I)$ for an integer $m\ge2$.
Assume that $\Gamma>2\mu^q$, $T_1<T^*$ and that, for some $\Lambda>1$,
\begin{equation}\label{eq:cauchy-data}
 \N(0,f(x)+g(x))\ge
 (1+\Lambda)\max\{|f'(x)|,|g'(x)|\}
 \qquad(x\in \mathcal I).
\end{equation}
Then there is a function $T$ on $B_{R^*}$ such that
$$
 0<T(x)\le T_1,\qquad |T'(x)|\le\Lambda^{-1}.
$$
The Cauchy solution exists for $x\in B_{R^*}$ and $0\le t<T(x)$,
and $u_t(x,t)\to+\infty$ locally uniformly as $t\uparrow T(x)$.

For each compact subinterval $K\Subset B_{R^*}$ there is a
$\gamma\in(0,1)$ such that $T\in C^{m,\gamma}(K)$. The conclusions of
Theorems~\ref{thm:main} and~\ref{thm:finite-main} hold on $K$,
as do those of Theorem~\ref{thm:spacing} if $m\ge3$.

If the data are real analytic on a neighbourhood of $\mathcal I$, the
conclusions on holomorphic extension in Theorem~\ref{thm:main}
and Corollary~\ref{cor:holomorphic} also hold.
\end{theorem}

Since $f+g\ge\Gamma$ and $\N(0,\cdot)$ is increasing on
$[\Gamma,\infty)$, it suffices for~\eqref{eq:cauchy-data} that
$$
  \N(0,\Gamma)\ge (1+\Lambda)\max_{\mathcal I}\bigl(|f'|+|g'|\bigr).
$$
For instance, fix $u_0\in C^{m+1}(\mathcal I)$ and $\tilde u_1\in C^m(\mathcal I)$ and take
$$
 u_1(x)=v_0+\tilde u_1(x).
$$
As $v_0\to\infty$, $\Gamma=2v_0+O(1)$ and $T_1\to0$, while
$f'$ and $g'$ remain fixed. Thus the theorem applies for all
sufficiently large $v_0$. The constant pair $f=-1$, $g=2v_0+1$
also satisfies the hypotheses for large $v_0$, so one of the two
Riemann variables may be negative initially.

\begin{proof}[Proof of Theorem~\ref{thm:application}]
The construction proceeds up to a fixed level $S=M$. A slope
bound independent of $M$ then allows passage to the limit.

\proofstep{The truncated problem}
Consider the triangle
$$
 \mathcal C=\{(x,t):t\ge0,\ |x|+t<R^*+T^*\}.
$$
Fix $M>\max_{\mathcal I}(f+g)$. Choose a smooth nondecreasing function $\chi_M$
with bounded derivative which agrees with the identity on $[\Gamma,M]$
and takes values in a compact subinterval of $(2\mu^q,\infty)$.
One possible choice is
$$
 \chi_M(z)=\Gamma+\int_\Gamma^z\vartheta_M(y)\,dy,
$$
where $\vartheta_M$ is smooth, has compact support in
$(2\mu^q,\infty)$, lies between zero and one, and equals one on
$[\Gamma,M]$.

Put $\N^M(t,z)=\N(t,\chi_M(z))$. The cutoff keeps the argument
of the power away from zero. Since $\N(t,y)>0$, $\N_S(t,y)>0$
and $\N_t(t,y)\ge0$ for $y>2\mu^q$, it follows that
$$
 \N^M>0,\qquad \N^M_z\ge0,\qquad \N^M_t\ge0 .
$$

Write $f_1=f$, $f_2=g$, $\underline f_i=\min_{\mathcal I} f_i$ and
$S^M=X_1^M+X_2^M$. Integrating $P_iX_i^M=\N^M(t,S^M)$ along the
characteristics gives
\begin{equation}\label{eq:iterate}
 X_i^M(x,t)=f_i(x-\epsilon_i t)
   +\int_0^t\N^M\bigl(s,S^M(x-\epsilon_i(t-s),s)\bigr)\,ds .
\end{equation}
For fixed $M$, the source is bounded and globally Lipschitz in its
second variable. The differences of successive approximations are
bounded by $C_M(L_Mt)^n/n!$, so the iterates converge uniformly on
$\mathcal C$. The same estimate gives uniqueness on each backward
cone.

For $1\le j\le m$, the equations for the spatial derivatives
have initial values $f_i^{(j)}$ and a common source of the form
$$
 \N_z^M(t,S^M)\,\partial_x^j S^M+F_j^M ,
$$
where $F_1^M=0$ and $F_j^M$ involves only derivatives of order less
than $j$. These are linear integral equations for the derivatives
of order $j$.

To justify the differentiation, take spatial difference quotients
at order $j-1$ on a compact cone lying strictly inside a larger one.
By induction, the averaged coefficients and the lower-order terms
converge uniformly. Gronwall's inequality then gives convergence of
the quotients to the solution of the linear integral equations.
The transport equations give the time derivatives. Hence $X_i^M$
are $C^m$ in the interior and locally up to the open base $t=0$.

\proofstep{Comparison with the scalar solution}
Let $t_M$ be the time at which $y$ reaches $M$. By~\eqref{eq:odeT},
$t_M\uparrow T_1$. For $0\le t\le t_M$, set
$$
 \underline X_i(t)=\underline f_i+\frac{y(t)-\Gamma}{2}.
$$
The two components sum to $y$, and $\Gamma\le y\le M$. Hence
$$
 P_i\underline X_i=\N(0,y)\le\N^M(t,y),\qquad
 \underline X_i(0)\le f_i .
$$
Start the iteration in~\eqref{eq:iterate} with $\underline X_i$.
Integration of the preceding inequalities shows that the first
iterate dominates $\underline X_i$. Since $\N^M$ is nondecreasing
in its second variable, each subsequent iterate dominates the
previous one. Passing to the limit and adding the components gives
$$
 S^M(x,t)\ge y(t)\qquad
 \text{for }(x,t)\in\mathcal C,\quad 0\le t\le t_M.
$$
In particular, $S^M(x,t_M)\ge M$ for every $x\in B_{R^*}$.

\proofstep{Slopes of the levels}
As in \cite[Lemma~4.3]{BHKSZ}, we use two directional derivatives.
For either choice of sign, set
$$
 \mathcal Z_i^\pm=(\partial_t\pm\Lambda\partial_x)X_i^M,\qquad i=1,2 .
$$
Differentiation of the truncated equations gives
$$
 P_i \mathcal Z_i^\pm
   =\N_z^M(t,S^M)(\mathcal Z_1^\pm+\mathcal Z_2^\pm)+\N_t^M(t,S^M).
$$
By~\eqref{eq:cauchy-data}, the initial values satisfy
$$
 \mathcal Z_i^\pm(x,0)=\N(0,f+g)+(\pm\Lambda-\epsilon_i)f_i'\ge0 .
$$
Since $\N_z^M,\N_t^M\ge0$, comparison along characteristics
gives $\mathcal Z_i^\pm\ge0$ throughout $\mathcal C$. With
$a=1/\Lambda<1$, this implies
\begin{equation}\label{eq:temp}
 |\partial_x X_i^M|\le a\,\partial_t X_i^M,\qquad
 \frac{\N^M(t,S^M)}{1+a}\le\partial_t X_i^M
                  \le\frac{\N^M(t,S^M)}{1-a}.
\end{equation}
The second pair of inequalities follows by substituting the first
into $P_iX_i^M=\N^M(t,S^M)$.

Along any segment $x=x(t)$ with $|x'(t)|\le1$,
$$
 \frac{d}{dt}X_i^M(x(t),t)
 \ge (1-a)\,\partial_t X_i^M(x(t),t)>0.
$$
Thus each component attains its maximum on a backward cone at
the vertex. In particular, monotonicity along vertical segments gives
$S^M(x,t)\ge f(x)+g(x)\ge\Gamma$.

Fix $x\in B_{R^*}$. Since $S^M(x,0)<M$ and $S^M(x,t_M)\ge M$,
there is a unique $E_M(x)\le t_M$ such that $S^M(x,E_M(x))=M$.
By implicit differentiation and~\eqref{eq:temp},
$$
 |E_M'(x)|
   =\frac{|S_x^M(x,E_M(x))|}{S_t^M(x,E_M(x))}\le a.
$$

Raising the cutoff leaves this crossing unchanged.
Take $M'>M$ and consider the first time at which either $S^M$ or
$S^{M'}$ reaches $M$ at $x$. On the backward cone from that point
both sums lie in $[\Gamma,M]$. Hence the two sources agree with
$\N$ there. Uniqueness on the cone shows that the two solutions
coincide up to the crossing. In particular, $E_{M'}(x)>E_M(x)$.

\proofstep{Passage to the blow-up curve}
The increasing limit
$$
 T(x)=\lim_{M\to\infty}E_M(x)
$$
satisfies $0<T(x)\le T_1$ and has Lipschitz constant at most $a$.
By the preceding step, the truncated solutions define a single
$C^m$ pair $(\phi,\psi)$ for $x\in B_{R^*}$ and $0<t<T(x)$.

To recover $u$, put $v=(\phi+\psi)/2$ and $w=(\phi-\psi)/2$. Since
$w_t=v_x$ and $w(x,0)=u_0'(x)$, the function
$$
 u(x,t)=u_0(x)+\int_0^t v(x,s)\,ds
$$
has $u_x=w$ and $u_t=v$. It solves~\eqref{eq:pde-intro}. Since
$S_t>0$ and $S(x,E_M(x))=M$, it follows that $S(x,t)\to\infty$
as $t\uparrow T(x)$. This excludes classical continuation through
any point of the graph.

For uniqueness, take $x\in B_{R^*}$ and $0<t<T(x)$. Choose $M$ so
that $t<E_M(x)$. Then $\Gamma\le S^M<M$ throughout the backward
cone of $(x,t)$. The original equation thus holds on this cone,
even where it extends beyond $B_{R^*}$. Its source
$2^{-p}|S|^p-\nu(t)S/2$ is locally Lipschitz in $S$. The integral
equations and Gronwall's inequality give uniqueness there. Two such
solutions agree on the overlap of their cones, since the backward
cone of any common point lies in both.

To check that blow-up is locally uniform, observe that for $S\ge\Gamma$,
$$
 0<2^{-p}-\frac{\mu}{2}\Gamma^{1-p}
 \le\frac{\N(t,S)}{S^p}\le2^{-p}.
$$
Consequently~\eqref{eq:temp} gives $\phi_t,\psi_t\asymp S^p$.
Integration in time gives
$$
 S(x,t)^{1-p}
   =(p-1)\int_t^{T(x)}\frac{S_t(x,s)}{S(x,s)^p}\,ds
   \asymp T(x)-t .
$$
The constants are uniform on compact subintervals. This proves
\eqref{eq:divergence} and completes the verification of
Hypothesis~\ref{hyp:first-order}. The finite regularity assertions
now follow from Theorems~\ref{thm:main} and~\ref{thm:finite-main},
and from Theorem~\ref{thm:spacing} when $m\ge3$.

\proofstep{Analytic data}
The cutoff $\chi_M$ need not be analytic. On cones where it is
inactive, analyticity follows by translating the initial data by
a small complex parameter.

Fix $(x_0,t_0)$ with $0<t_0<T(x_0)$ and choose $M$ and $t_1$ so
that $t_0<t_1<E_M(x_0)$. On the closed cone
$$
 Q=\{(x,t):0\le t\le t_1,\ |x-x_0|\le t_1-t\}
$$
the monotonicity along segments gives
$$
 \Gamma\le S^M(x,t)\le S^M(x_0,t_1)=:S_1<M .
$$
The cone has positive distance from the sloping sides of $\mathcal C$.
By continuity, $S^M<M$ on all sufficiently small real spatial
translates of $Q$. The lower bound $\Gamma$ holds throughout
$\mathcal C$, so on each of these translates the source is $\N$.

For $V\in C(Q,\mathbb C^2)$ close to $X^M$ in the uniform norm and
for small $\zeta\in\mathbb C$, put
$$
 \begin{aligned}
 (\mathcal Q_\zeta V)_i(x,t)
   &=f_i(x-\epsilon_i t+\zeta)\\
   &\quad+\int_0^t\N\bigl(s,(V_1+V_2)(x-\epsilon_i(t-s),s)\bigr)\,ds .
 \end{aligned}
$$
Every integration path stays in $Q$. The data extend holomorphically
to a complex neighbourhood of its compact base. Since $\Gamma>0$,
the branch of $z^p$ positive on the positive real axis is holomorphic
in a neighbourhood of $[\Gamma,S_1]$. Thus for some $\varepsilon_0>0$
and all $V$ with $\|V-X^M\|_\infty\le\varepsilon_0$, the integrand
is holomorphic in the two components of $V$ and uniformly Lipschitz
in them, with constant $C$ for the maximum norm.

To obtain a contraction on all of $Q$, use the equivalent norm
$$
 \|V\|_\varpi=\sup_{(x,t)\in Q}e^{-\varpi t}\max_{i=1,2}|V_i(x,t)|.
$$
Take $\varpi>2C$ and choose $\varepsilon>0$ with
$e^{\varpi t_1}\varepsilon<\varepsilon_0$. For $V,W$ in the closed ball
of radius $\varepsilon$ centred at $X^M$ in this norm, integration yields
$$
 \|\mathcal Q_\zeta V-\mathcal Q_\zeta W\|_\varpi
 \le \frac{C}{\varpi}\|V-W\|_\varpi .
$$
Since $\mathcal Q_0X^M=X^M$, there exists $\zeta_0>0$ such that
$$
 \|\mathcal Q_\zeta X^M-X^M\|_\varpi<\varepsilon/2
 \qquad (|\zeta|<\zeta_0).
$$
Hence $\mathcal Q_\zeta$ maps the ball into itself.

Starting from $X^M$, the iterates are holomorphic in $\zeta$ at
each point of $Q$ and converge uniformly on $Q\times\{|\zeta|<\zeta_0\}$.
Their limit is therefore holomorphic in $\zeta$. For real $\zeta$,
the translate $X^M(x+\zeta,t)$ belongs to the ball by uniform
continuity, after decreasing $\zeta_0$ if necessary. It satisfies the
same integral equation, so uniqueness identifies it with the limit.

It follows that $X^M(\cdot,t_0)$ is analytic on a segment about
$x_0$. This segment is non-characteristic for~\eqref{eq:first-system}.
The Cauchy--Kowalevski theorem gives a jointly analytic solution
near $(x_0,t_0)$ with these data. On small triangles above and below
the segment, integration along characteristics from $t_0$ and
Gronwall's inequality give uniqueness in both time directions.
Thus the analytic solution agrees with $X^M$, and hence with
$(\phi,\psi)$, near $(x_0,t_0)$. Since the point was arbitrary,
Theorem~\ref{thm:main} and Corollary~\ref{cor:holomorphic} apply.
\end{proof}

\Needspace{8\baselineskip}
\subsection{Analytic examples for every damping strength}\label{sec:examples}

Fix $\mu\ge0$ and the interval $\mathcal I$ of Theorem~\ref{thm:application}.
The first example exhibits a logarithmic term at a horizontal
tangent. In the second, two solutions have the same constant blow-up
time and different level spacings.

\Needspace{7\baselineskip}
\subsubsection*{A nonzero logarithmic coefficient}

Take $p=2$ and
$$
 u_0(x)=0,\qquad u_1(x)=v_0+a x^2,\qquad a>0 .
$$
Here $\Gamma=2v_0$, and Theorem~\ref{thm:application} applies for
all sufficiently large $v_0$. By symmetry, $E_M'(0)=T'(0)=0$.

A negative upper bound for $E_M''(0)$ independent of $M$ will
give $T''(0)<0$. Consider the backward cone of $(0,E_M(0))$ for
a solution truncated at a higher level. Since $S$ attains its maximum
at the vertex, the source on this cone is $\N$ itself.

Recall that $H_i=\partial_t X_i$. By~\eqref{eq:temp} and $S\ge\Gamma$,
$$
 0\le\frac{\N_t}{H_i}
 \le\frac{(1+\Lambda^{-1})\mu}{(1+t)^2(S/2-\mu/(1+t))}
 \le c_\mu:=\frac{(1+\Lambda^{-1})\mu}{\Gamma/2-\mu}.
$$
Initially $\partial_x^2 X_i(x,0)=2a$ and
$$
 H_i(x,0)=(v_0+ax^2)^2-\mu(v_0+ax^2)-2a\epsilon_i x .
$$
Choose $\delta_0>0$ such that $\delta_0 H_i(x,0)\le2a$ for
$i=1,2$ and all $x\in \mathcal I$. Put
$$
 \delta(t)=\delta_0 e^{-c_\mu t},\qquad
 \Xi_i=\partial_x^2 X_i-\delta(t)H_i .
$$
Then $\Xi_i(x,0)\ge0$, and differentiating the transport equations
gives
$$
 P_i\Xi_i=\N_S(\Xi_1+\Xi_2)+\N_{SS}S_x^2+
                 \delta(t)(c_\mu H_i-\N_t).
$$
The choice of $c_\mu$ makes the last term nonnegative. Since
$\N_{SS}\ge0$, comparison as in~\eqref{eq:cooperative} gives
$\Xi_i\ge0$. Adding the two inequalities yields
$$
 S_{xx}\ge\delta(t)S_t .
$$

Differentiating $S(x,E_M(x))=M$ twice at zero and using $E_M'(0)=0$
gives
$$
 E_M''(0)=-\frac{S_{xx}(0,E_M(0))}{S_t(0,E_M(0))}
          \le-\delta_0 e^{-c_\mu E_M(0)} .
$$
The convergence in $C^2$ proved in Theorem~\ref{thm:main} now gives
$$
 T''(0)\le-\delta_0 e^{-c_\mu T(0)}<0 .
$$
Since $b=1-(T')^2$, the logarithmic coefficient in
Theorem~\ref{thm:spacing} is
$$
 -\tfrac13 b(0)b''(0)=\tfrac23 T''(0)^2>0 .
$$
Thus the spacing has no ordinary cubic expansion at the origin.
Moreover, $T''$ remains negative near zero and $T'(0)=0$, so
$b'=-2T'T''\ne0$ for all sufficiently small $|x|>0$. At these
centres the logarithmic rate in~\eqref{eq:component-rate} is attained.

\Needspace{8\baselineskip}
\subsubsection*{Two solutions with the same blow-up curve}

Let $p\ge2$ and look for a solution of the form
$$
 u(x,t)=\frac{a}{2}x^2+\bar u(t),\qquad a>0.
$$
As long as $\bar v=\bar u'$ is positive, it satisfies
$$
 \bar v'=\bar v^p-\nu(t)\bar v+a .
$$
For two distinct values of $a$, prescribe the same small blow-up
time $T>0$. For $R=\bar v^{1-p}$ the terminal value problem is
$$
 R'=-\frac1q\bigl(1-\nu(t)R+a(R_+)^{q+1}\bigr),\qquad
 R(T)=0 ,
$$
where $R_+=\max\{R,0\}$.

For both values of $a$ the right-hand side is $C^1$ near $(0,0)$.
Thus for small $T$ both solutions exist on $[0,T]$ and have uniformly
bounded second derivatives. Since $R'(T)=-1/q$,
$$
 R(T-s)=s/q+O(s^2)>0\qquad(0<s\le T)
$$
for $T$ small enough. Hence $\bar v=R^{-q}$ blows up at $T$ and
$\bar v(0)\sim(q/T)^q$ as $T\downarrow0$.

The initial Riemann variables are
$$
 f(x)=\bar v(0)+ax,\qquad g(x)=\bar v(0)-ax .
$$
In particular, $\Gamma=2(\bar v(0)-a(R^*+T^*))\to\infty$ as $T\downarrow0$.
Thus~\eqref{eq:cauchy-data} and $T_1<T^*$ hold for both choices of
$a$. The equation for $\bar v$ is analytic for $\bar v>0$, so $u$ is analytic
on $0\le t<T$.

For both solutions $E(x,r)$ is independent of $x$, and the constant
graph gives $b=q$ and $c=q\nu(T)/2$.

If $p>2$, then $u_T''=a$, so Theorem~\ref{thm:spacing} gives
$$
 \lim_{r\downarrow0}
 \frac{T-E(x,r)-qr-\tfrac12 q\nu(T)r^2}{r^{q+2}}
 =-\frac{qa}{q+2}.
$$
When $\mu=0$, this also follows by direct integration of the equation
for $R$, which gives
$$
 T-E(x,r)=q\int_0^r\frac{dz}{1+a z^{q+1}} .
$$

If $p=2$, then $b=1$, so the logarithmic coefficient vanishes.
Since $h''=a$, formula~\eqref{eq:cubic} gives
$$
 T-E(x,r)=r+\frac{\nu(T)}2r^2
   +\frac{\nu(T)^2-\nu'(T)-a}{3}r^3+O(r^{3+\gamma}).
$$
The two solutions have the same blow-up time, but the coefficient
of $r^{q+2}$ differs for $p>2$, as does that of $r^3$ for $p=2$.

\Needspace{8\baselineskip}
\section*{Declarations}
\noindent\textbf{Funding.} No funding was received for this work.\par
\noindent\textbf{Competing interests.} The author has no competing interests to declare.\par
\noindent\textbf{Data availability.} No datasets were generated or analysed in this study.

\Needspace{9\baselineskip}
\phantomsection
\pdfbookmark[1]{References}{references}

\end{document}